\documentclass[11pt,reqno,oneside]{amsart}
\usepackage[T1]{fontenc}
\usepackage{lmodern,amsmath,amssymb,mathtools,microtype}
\usepackage[letterpaper,textwidth=6.22in,textheight=8.68in,centering]{geometry}
\usepackage{xcolor}
\definecolor{linkblue}{RGB}{29,58,91}
\usepackage[colorlinks=true,linkcolor=blue,citecolor=blue,urlcolor=blue]{hyperref}
\hypersetup{pdftitle={A two-sided estimate for the second conformal eigenvalue of a torus},
 pdfsubject={Conformal spectrum of Riemannian two-tori}}

\numberwithin{equation}{section}
\newtheorem{theorem}{Theorem}[section]
\newtheorem{proposition}[theorem]{Proposition}
\newtheorem{lemma}[theorem]{Lemma}
\newtheorem{corollary}[theorem]{Corollary}

\newcommand{\R}{\mathbb R}
\newcommand{\C}{\mathbb C}
\newcommand{\Z}{\mathbb Z}
\newcommand{\B}{\mathbb B}

\newcommand{\dd}{\mathop{}\!\mathrm{d}}
\newcommand{\Area}{\operatorname{Area}}
\newcommand{\Id}{\operatorname{Id}}
\newcommand{\ind}{\mathbf 1}

\newcommand{\distort}{K}
\newcommand{\beurl}{\mathcal T}
\newcommand{\av}[1]{\langle #1\rangle}

\allowdisplaybreaks[1]
\title[An upper bound for the second conformal eigenvalue]
 {An upper bound for the second conformal eigenvalue on 2-tori}
\date{}
\author{Fan Kang}
\address{Yau Mathematical Sciences Center, Tsinghua University, Beijing, China}
\email{fankangmath@163.com}

\begin{document}

\begin{abstract}
 Let $T_{a,b}=\C/(\Z+(a+ib)\Z)$ be the
flat torus of modulus $a+ib$, where $0\le a\le\tfrac12$ and
$b\ge\sqrt{1-a^2}$. Denote by $\Lambda_k(a,b)$ the supremum of the
$k$-th positive Laplace eigenvalue over all smooth unit-area metrics
conformal to the flat metric on $T_{a,b}$. We prove that
\[
 \Lambda_2(a,b)\le\min\left\{
   \frac{2\pi^2(1+a^2+b^2)}{b}+8\pi,\,
   \frac{(8+\sqrt{30})\pi^2(2+a^2+b^2)}{6b},\,
   16\pi+\frac{2\pi^2}{b}
 \right\}.
\]
The identity $\Lambda_2(a,b)=4\pi^2/b+8\pi$ holds if and only if
$a^2+b^2=1$. In each such class, a maximizing sequence converges to
a flat torus homothetic to $T_{a,b}$ with a round sphere attached at
one point. The areas of the torus and the sphere are in the ratio
$\pi:2b$.

For every $k\ge1$, we also prove
$\Lambda_k(a,b)\le 8\pi k+(2\pi^2/b)\lceil k/2\rceil$.
For fixed $k$, this gives $\Lambda_k(a,b)=8\pi k+O(b^{-1})$ as
$b\to\infty$, uniformly in $a$, and recovers the formula
$I_k(T)=8\pi k$ for the Friedlander--Nadirashvili invariants of
the torus.
\end{abstract}

\maketitle

\section{Introduction}

Let $(M, g)$ be a closed surface endowed with a Riemannian metric $g$, and let $\Delta_g$ denote the Laplace-Beltrami operator on $(M, g)$. It is well known that the spectrum of $\Delta_g$ satisfies
\[
 0 = \lambda_0(M, g) < \lambda_1(M, g) \le \lambda_2(M, g) \le \dots \le \lambda_k(M, g) \le \dots \to +\infty,
\]
where each eigenvalue is repeated according to its multiplicity. The normalized eigenvalue functional of $g$ is defined by
\[
 \bar{\lambda}_k(M, g) = \lambda_k(M, g) \operatorname{Area}(M, g),
\]
which is a scale-invariant quantity. For $k=1$, the Yang--Yau inequality \cite{YY} gives $\bar{\lambda}_1(M, g) \le 8\pi(\gamma+1)$, where $\gamma$ is the genus of $M$. On the other hand, for general $k \ge 1$, Korevaar \cite{Kor} proved that there exists a constant $C(M)$ depending only on the topology of $M$ such that $\bar{\lambda}_k(M, g) \le C(M)k$.

Moreover, given a conformal class $[g] = \{\omega g : \omega > 0\}$ on $M$, one can define the conformal eigenvalue of $(M, [g])$ by
\[
 \Lambda_k(M, [g]) = \sup_{g' \in [g]} \bar{\lambda}_k(M, g'),
\]
and the topological eigenvalue of $M$ by
\[
 \Lambda_k(M) = \sup_{[g]} \Lambda_k(M, [g]),
\]
where the supremum is taken over all conformal classes $[g]$ on $M$. The conformal
spectrum was introduced by Colbois--El Soufi~\cite{CES}. In this paper,
we focus on $\Lambda_2$ on two-dimensional tori.

We recall several results on $\Lambda_k(M)$. For the
sphere, Hersch~\cite{Her} proved that $\Lambda_1(S^2)=8\pi$, with equality
attained only by round metrics. Karpukhin--Nadirashvili--Penskoi--Polterovich~\cite[Theorem~1.2]{KNPP} later showed that
$\Lambda_k(S^2)=8\pi k$ for all $k\ge1$. For $k\ge2$, every smooth
metric $g$ satisfies $\bar{\lambda}_k(S^2,g)<8\pi k$, and there is a
maximizing sequence whose limiting surface is a union of $k$ touching
identical round spheres. For the real projective plane, Li--Yau~\cite{LY} proved that
$\Lambda_1(\mathbb{R}P^2)=12\pi$, with the standard metric as the
unique maximizer up to isometry and scaling.
For $k\ge2$, Karpukhin~\cite{Kar-RP2} proved that
$\Lambda_k(\mathbb{R}P^2)=4\pi(2k+1)$.
The limiting surface of a maximizing sequence consists of a standard
projective plane and $k-1$ identical round spheres touching at points,
with the areas of the projective plane and each sphere in the ratio $3:2$. For the
torus, Nadirashvili~\cite{Nad} proved that $\Lambda_1(T)=8\pi^2/\sqrt{3}$.
The flat equilateral metric is the unique maximizer up to isometry and
scaling. See also~\cite{ESIR,Gir}. More recently, Pigazzini~\cite{Pigazzini} proved that
$\Lambda_2(T)=8\pi^2/\sqrt{3}+8\pi$ and that the equilateral conformal
class admits a maximizing sequence whose limiting surface consists of a
flat equilateral torus and a round sphere. For a closed orientable surface $M$
of genus two, Nayatani--Shoda~\cite{NS} proved that
$\Lambda_1(M)=16\pi$. They exhibited a
one-parameter family of singular metrics attaining this value,
including one on the Bolza surface.

We now turn to the conformal eigenvalues $\Lambda_k(T,[g])$ of the torus.
By uniformization, every Riemannian torus is conformally equivalent to a
flat torus $T_{a,b}=\mathbb{R}^2/(\mathbb{Z}(1,0)\oplus\mathbb{Z}(a,b))$
with $(a,b)$ in the fundamental domain
\[
 \mathcal M=\bigl\{(a,b)\in\mathbb{R}^2:
 0\le a\le\tfrac12,\ b\ge\sqrt{1-a^2}\bigr\}.
\]
We denote the induced Euclidean metric by $g_{a,b}$ and write
$\Lambda_k(a,b)=\Lambda_k(T_{a,b},[g_{a,b}])$.
El Soufi--Ilias--Ros~\cite{ESIR} and El Soufi--Ilias~\cite{EI}
proved that $\Lambda_1(a,b)=4\pi^2/b$ on the arc $a^2+b^2=1$, with
the supremum attained by $g_{a,b}$. Kao--Lai--Osting~\cite{KLO}
studied the maximization of higher conformal eigenvalues on tori numerically.
For any closed surface $(M,g)$, Karpukhin--Stern~\cite{KS} and
Eddaoudi--Girouard~\cite{EG} independently proved that
\begin{equation}\label{eq:general}
 \Lambda_2(M,[g])\le 4A_c(M,[g]),
\end{equation}
where $A_c(M,[g])$ denotes the conformal area. For tori, Kang~\cite[Theorem~1.1]{Kang} obtained the bound
\[
 \Lambda_2(a,b)\le U(a,b)
 :=\frac{16\pi^2}{3\sqrt{6}\,b}
   \frac{3(a^2+b^2)+S}{a^2+b^2+S}
   \sqrt{2+a^2+b^2+S},
\]
where $S=\sqrt{(a^2+b^2)(8+a^2+b^2)}$. Theorem~B of Colbois--El Soufi~\cite{CES} and the identity
$\bar\lambda_1(T_{a,b},g_{a,b})=4\pi^2/b$ give
\[
 \Lambda_2(a,b)\ge \Lambda_1(a,b)+8\pi
 \ge \frac{4\pi^2}{b}+8\pi
 \qquad\text{for every }(a,b)\in\mathcal M.
\]

In this paper, we give an upper bound for $\Lambda_2(a,b)$ throughout
$\mathcal M$. More precisely, we prove the following theorem.

\begin{theorem}\label{thm:main-intro}
For every $(a,b)\in\mathcal M$,
\begin{equation}\label{eq:main-intro}
 \Lambda_2(a,b)\le \min\left\{
   \frac{2\pi^2(1+a^2+b^2)}{b}+8\pi,\,
   \frac{(8+\sqrt{30})\pi^2(2+a^2+b^2)}{6b},\,
   16\pi+\frac{2\pi^2}{b}
 \right\}.
\end{equation}
Moreover, $\Lambda_2(a,b)=4\pi^2/b+8\pi$ if and only if $a^2+b^2=1$.
In each such conformal class, no smooth metric attains the supremum,
and there is a maximizing sequence whose limit is a flat torus homothetic
to $(T_{a,b},g_{a,b})$ with a round sphere attached at one point.
The areas of the torus and the sphere are in the ratio $\pi:2b$.
\end{theorem}

The last term in \eqref{eq:main-intro} follows by taking $k=2$ in the
following estimate, proved in Section~\ref{sec:cylinder}.

\begin{theorem}\label{thm:cylinder}
For every $(a,b)\in\mathcal M$ and every integer $k\ge1$,
\begin{equation}\label{eq:degeneration}
 \Lambda_k(a,b)
 \le 8\pi k+ \frac{2\pi^2}{b}\left\lceil\frac{k}{2}\right\rceil .
\end{equation}
\end{theorem}

As a corollary, we recover the torus case of Theorems~1.4(i) and~2.8
of Karpukhin--Medvedev~\cite{KM}.

\begin{corollary}\label{cor:fn-torus}
For every integer $k\ge1$, the $k$-th Friedlander--Nadirashvili
invariant of the torus is
\[
 I_k(T)=\inf_{(a,b)\in\mathcal M}\Lambda_k(a,b)=8\pi k.
\]
Moreover,
\[
 \Lambda_k(a,\infty):=\lim_{b\to\infty}\Lambda_k(a,b)=I_k(T)=8\pi k,
\]
with convergence uniform for $0\le a\le\tfrac12$.
\end{corollary}

\subsection*{Sketch of the proofs}

To bound $\Lambda_2(a,b)$, we fold the product embeddings $Y_r$ in
\eqref{eq:product} across spherical caps. The degree argument of
Karpukhin and Stern~\cite{KS} gives a test map whose coordinates are
orthogonal to constants and to a first eigenfunction. For $r=2/3$,
estimating the Dirichlet energy on the two branches gives the middle
term in \eqref{eq:main-intro}. For the Clifford torus ($r=1/2$), we
vary the parametrization at fixed periods to reduce distortion where
one of the conformal factors concentrates. Together with the cylinder
estimate \eqref{eq:degeneration}, this gives the first term. On the
arc $a^2+b^2=1$, this bound is sharp. A maximizing sequence is
obtained by attaching a round sphere to the flat torus at one point,
with the two components scaled to have the same first positive
eigenvalue.

To prove \eqref{eq:degeneration}, we restrict the Rayleigh quotient
to functions of the vertical coordinate. A $k$-th eigenfunction of
the resulting periodic problem has a nodal interval $I$ of length at
least $b/(2\lceil k/2\rceil)$. Cutting the torus along the horizontal
circle through the midpoint of $I$ gives a cylinder that embeds
conformally in $S^2$. Comparison with $\Lambda_k(S^2)=8\pi k$ gives
the leading term, and the cutoff functions contribute $\pi^2/|I|$.
Since $\Lambda_k(a,b)\ge8\pi k$, the estimate also gives convergence
to $8\pi k$ uniformly in $a$ as $b\to\infty$, proving
Corollary~\ref{cor:fn-torus}.

\par\medskip
\noindent\textbf{Use of generative AI.}
The author wrote the initial version of this manuscript. In preparing
subsequent versions, the author used ChatGPT (GPT-6.2) to help
develop the mathematical arguments and to draft and revise the text.
The author takes full responsibility for the content of the final
manuscript, including the correctness of all arguments and results.

\section{Test maps for the second eigenvalue on tori}\label{sec:folds}

\subsection{Test maps on Riemannian surfaces via folding}

In this subsection, we use the Dirichlet energy of sphere-valued test
maps to obtain an upper bound for the second eigenvalue on closed
Riemannian surfaces.

For $n\ge2$, let $\B^{n+1}\subset\R^{n+1}$ be the open unit ball,
and write points of the unit sphere
$S^{2n+1}\subset\R^{n+1}\times\R^{n+1}$ as pairs $(p,q)$.
For $q\ne0$, let $R_q\in O(n+1)$ denote the orthogonal reflection
across $q^\perp$, given by
\[
 R_q(x)=x-\frac{2\langle x,q\rangle}{|q|^2}\,q.
\]
With this notation, we recall the following degree criterion of
Karpukhin--Stern.

\begin{lemma}[Karpukhin--Stern, {\cite[Lemma~4.2]{KS}}]
\label{lem:KS}
Let $F:S^{2n+1}\to S^{2n+1}$ be a continuous map satisfying
\begin{equation}\label{eq:ks-values}
 F(p,q)=(p/|p|,0) \qquad \text{when } |p|\ge|q|
\end{equation}
and
\begin{equation}\label{eq:ks-reflection}
 F(R_qp,-q)=(R_q\oplus R_q)F(p,q) \qquad \text{when } |q|>0.
\end{equation}
Then $F$ has nonzero degree.
\end{lemma}

We now use Lemma~\ref{lem:KS}
to construct test maps on a closed connected Riemannian surface
$(M,g)$. Let $S^n=\partial\B^{n+1}$ be equipped with the round
metric $g_{S^n}$. For $F\in W^{1,2}(M,S^n)$, denote its Dirichlet
energy by
\[
 E_g(F)=\frac12\int_M |dF|_g^2\,\dd A_g.
\]
To estimate $\lambda_2(g)$, we construct a map in the family below
whose coordinate functions are orthogonal to constants and to a
 first eigenfunction.

\begin{lemma}\label{lem:selection}
Let $(M,g)$ be a closed connected Riemannian surface. Suppose that
the maps $\Phi_{p,q}\in W^{1,2}(M,S^n)$ depend continuously on
$(p,q)\in\overline{\B}^{n+1}\times\overline{\B}^{n+1}$ in
$L^1(M,\dd A_g)$ and satisfy
\[
 \Phi_{p,q}\equiv p \quad\text{if } |p|=1,
 \qquad
 \Phi_{R_qp,-q}=R_q\circ\Phi_{p,q} \quad\text{if } |q|=1.
\]
Then there exist $p\in\B^{n+1}$ and $q\in\overline{\B}^{n+1}$
such that
\[
 \lambda_2(g)\Area(M,g)\le 2E_g(\Phi_{p,q}).
\]
\end{lemma}

\begin{proof}
Fix a real $\lambda_1(g)$-eigenfunction $f$ on $M$. Define
\[
 \Psi\colon\overline{\B}^{n+1}\times\overline{\B}^{n+1}
 \longrightarrow\R^{n+1}\times\R^{n+1}
\]
by
\begin{equation}\label{eq:psi}
 \Psi(p,q)=\frac{1}{\Area(M,g)}
 \left(
   \int_M \Phi_{p,q}\,\dd A_g,\,
   \int_M f\Phi_{p,q}\,\dd A_g
 \right).
\end{equation}
Since $(p,q)\mapsto\Phi_{p,q}$ is continuous in $L^1(M,\dd A_g)$
and $f$ is bounded, $\Psi$ is continuous.

We claim that $\Psi$ has a zero. Suppose, to the contrary, that
$\Psi$ is nowhere zero. Identify $S^{2n+1}$ with
$\partial\bigl(\overline{\B}^{n+1}\times\overline{\B}^{n+1}\bigr)$
by the homeomorphism $H$ given by
\begin{equation}\label{eq:homeo}
 H(p,q)=\frac{(p,q)}{\max\{|p|,|q|\}}.
\end{equation}
Since $\Psi/|\Psi|$ is continuous on the whole product of balls,
its restriction to the boundary is null-homotopic. Consequently,
the map
\[
 (\Psi/|\Psi|)\circ H\colon S^{2n+1}\to S^{2n+1}
\]
has degree zero.

To obtain a contradiction, we verify the hypotheses of
Lemma~\ref{lem:KS} for $(\Psi/|\Psi|)\circ H$. We begin with
\eqref{eq:ks-values}. When $|p|=1$, we have $\Phi_{p,q}\equiv p$.
Since $\int_M f\,\dd A_g=0$, it follows from \eqref{eq:psi} that
\begin{equation}\label{eq:p-unit}
 \Psi(p,q)=(p,0) \qquad (|p|=1).
\end{equation}
Now let $(p,q)\in S^{2n+1}$ with $|p|\ge|q|$. By \eqref{eq:homeo},
the first component of $H(p,q)$ is the unit vector $p/|p|$.
Applying \eqref{eq:p-unit} at $H(p,q)$ therefore gives
\begin{equation}\label{eq:comp-values}
 \left(\frac{\Psi}{|\Psi|}\circ H\right)(p,q)
 =\left(\frac{p}{|p|},0\right)
 \qquad (|p|\ge|q|).
\end{equation}
We now verify \eqref{eq:ks-reflection}. If $|p|=1$ and $q\ne0$, then $|R_qp|=1$, so
\eqref{eq:p-unit} gives
\[
 \Psi(R_qp,-q)=(R_qp,0)=(R_q\oplus R_q)\Psi(p,q).
\]
If $|q|=1$, then $\Phi_{R_qp,-q}=R_q\circ\Phi_{p,q}$. Substituting into
\eqref{eq:psi} and using the linearity of $R_q$ in each integral,
we obtain
\[
  \Psi(R_qp,-q)
  =(R_q\oplus R_q)\Psi(p,q).
\]
Thus, whenever $\max\{|p|,|q|\}=1$ and $q\ne0$, we have
$\Psi(R_qp,-q)=(R_q\oplus R_q)\Psi(p,q)$. Since $R_q\oplus R_q$ is orthogonal, we have
$|\Psi(R_qp,-q)|=|\Psi(p,q)|$. Hence
\begin{equation}\label{eq:psi-ref}
 \frac{\Psi(R_qp,-q)}{|\Psi(R_qp,-q)|}
 =(R_q\oplus R_q)\frac{\Psi(p,q)}{|\Psi(p,q)|}.
\end{equation}
For $(p,q)\in S^{2n+1}$ with $q\ne0$, \eqref{eq:homeo} and
$|R_qp|=|p|$ give
\[
 H(R_qp,-q)
 =\frac{(R_qp,-q)}{\max\{|p|,|q|\}}
 =\left(
   R_q\!\left(\frac{p}{\max\{|p|,|q|\}}\right),
   -\frac{q}{\max\{|p|,|q|\}}
  \right).
\]
The second component of $H(p,q)$ is $q/\max\{|p|,|q|\}$, so
$R_{\,q/\max\{|p|,|q|\}}=R_q$. Thus
\eqref{eq:psi-ref}, evaluated at $H(p,q)$, gives
\begin{equation}\label{eq:comp-ref}
 \left(\frac{\Psi}{|\Psi|}\circ H\right)(R_qp,-q)
 =(R_q\oplus R_q)
   \left(\frac{\Psi}{|\Psi|}\circ H\right)(p,q)
 \qquad (q\ne0).
\end{equation}
By \eqref{eq:comp-values} and \eqref{eq:comp-ref},
Lemma~\ref{lem:KS} gives
$\deg\bigl((\Psi/|\Psi|)\circ H\bigr)\ne0$, a contradiction.
Thus $\Psi(p,q)=0$ for some $(p,q)$, with $|p|<1$ by
\eqref{eq:p-unit}.

At these parameters, \eqref{eq:psi} implies that each coordinate of
$\Phi_{p,q}$ is orthogonal to both $1$ and $f$ in $L^2(M,\dd A_g)$.
Applying the variational characterization of $\lambda_2(g)$ to each
coordinate and summing, we obtain
\[
 \lambda_2(g)\Area(M,g)
 =\lambda_2(g)\int_M |\Phi_{p,q}|^2\,\dd A_g
 \le \int_M |d\Phi_{p,q}|_g^2\,\dd A_g
 =2E_g(\Phi_{p,q}).
\]
\end{proof}

We now construct a family of test maps for Lemma~\ref{lem:selection}
by composing conformal transformations of $S^n$ with folding maps.

In the parametrization of Montiel--Ros~\cite{MR}, the conformal
transformation of $S^n$ with parameter $\xi\in\B^{n+1}$ is given by
\[
 \gamma_\xi(x)=
 \frac{x+(\mu_\xi\langle\xi,x\rangle+\lambda_\xi)\xi}
      {\lambda_\xi(1+\langle\xi,x\rangle)},\qquad x\in S^n,
\]
where $\lambda_\xi=(1-|\xi|^2)^{-1/2}$ and
$\mu_\xi=\lambda_\xi^2/(1+\lambda_\xi)$.
Every conformal diffeomorphism of $S^n$ has the form
$R\circ\gamma_\xi$ for some $R\in O(n+1)$ and $\xi\in\B^{n+1}$.
Since $R$ preserves the round metric,
\begin{equation}\label{eq:weight}
 (R\circ\gamma_\xi)^*g_{S^n}=\gamma_\xi^*g_{S^n}=W_\xi g_{S^n},
 \qquad
 W_\xi(x)=\frac{1-|\xi|^2}{(1+\langle\xi,x\rangle)^2}.
\end{equation}

We next recall the folding map introduced by Nadirashvili~\cite{Nadirashvili2002}.
For $q\in\overline{\B}^{n+1}$, define the spherical cap $C_q$ by
\[
 C_q=
 \begin{cases}
  S^n, & q=0,\\
  \{x\in S^n:\langle x,q/|q|\rangle\le 1-|q|\},
       & 0<|q|\le1.
 \end{cases}
\]
For $q\ne0$, $C_q$ is a proper closed spherical cap. For any such
cap $C$, let $\sigma_C$ denote the conformal reflection across
$\partial C$. It fixes $\partial C$ pointwise and interchanges the
two components of $S^n\setminus\partial C$. The associated folding
map $F_C:S^n\to C$ is given by
\[
 F_C(x)=
 \begin{cases}
  x,           & x\in C,\\
  \sigma_C(x), & x\in S^n\setminus C.
 \end{cases}
\]
For $q=0$, set $F_{C_0}=\Id$.

Given a smooth map $Y:M\to S^n$ and conformal transformations
$\alpha,\beta$ of $S^n$, we construct a test map by folding
$\alpha\circ Y$ into $C$ and then applying $\beta$. Set
\[
 \Phi_C=\beta\circ F_C\circ\alpha\circ Y,
 \qquad
 \Omega=(\alpha\circ Y)^{-1}(C).
\]
On $\Omega$, the map $\Phi_C$ agrees with $\beta\circ\alpha\circ Y$,
while on $M\setminus\Omega$ it agrees with
$\beta\circ\sigma_C\circ\alpha\circ Y$. Writing
$\beta\circ\alpha=R_1\circ\gamma_\xi$ and
$\beta\circ\sigma_C\circ\alpha=R_2\circ\gamma_\zeta$, we obtain
\begin{equation}\label{eq:energy}
 E_g(\Phi_C)
 =\frac12\left(
   \int_\Omega (W_\xi\circ Y)|dY|_g^2\,\dd A_g
   +\int_{M\setminus\Omega}(W_\zeta\circ Y)|dY|_g^2\,\dd A_g
 \right).
\end{equation}

Applying Lemma~\ref{lem:selection} to the family
$\gamma_p\circ F_{C_q}\circ\alpha\circ Y$ and bounding the two weights
in \eqref{eq:energy} by their pointwise maximum gives the following
estimate.

\begin{lemma}\label{lem:folded-estimate}
Let $(M,g_0)$ be a closed connected Riemannian surface, and let
$Y:M\to S^n$ be a smooth map such that $Y_*(\dd A_{g_0})$ has
no atoms. Then
\[
 \Lambda_2(M,[g_0])
 \le \sup_{\xi,\zeta\in\B^{n+1}}
     \int_M \max\{W_\xi\circ Y,W_\zeta\circ Y\}
             |dY|_{g_0}^2\,\dd A_{g_0}.
\]
\end{lemma}

\begin{proof}
Fix $g\in[g_0]$ and a conformal transformation $\alpha$ of $S^n$.
By assumption, $Y_*(\dd A_{g_0})$ has no atoms. Since $\dd A_g$ and
$\dd A_{g_0}$ are equivalent and $\alpha$ is a diffeomorphism,
$(\alpha\circ Y)_*(\dd A_g)$ also has no atoms.
For $|p|=1$, set $\gamma_p(x)=p$ for all $x\in S^n$. Define
\[
 \Phi_{p,q}=\gamma_p\circ F_{C_q}\circ\alpha\circ Y,
 \qquad
 (p,q)\in\overline{\B}^{n+1}\times\overline{\B}^{n+1}.
\]
Each $\Phi_{p,q}$ is Lipschitz and hence belongs to $W^{1,2}(M,S^n)$.
By construction, $\Phi_{p,q}\equiv p$ when $|p|=1$. When $|q|=1$,
the caps $C_q$ and $C_{-q}$ are opposite hemispheres, so
$F_{C_{-q}}=R_q\circ F_{C_q}$. Together with
$\gamma_{R_qp}\circ R_q=R_q\circ\gamma_p$, this gives
\[
 \Phi_{R_qp,-q}=R_q\circ\Phi_{p,q}\qquad (|q|=1).
\]

We now prove that $(p,q)\mapsto\Phi_{p,q}$ is continuous in
$L^1(M,\dd A_g)$. Let $(p_j,q_j)\to(p,q)$. If $q\ne0$, the
reflection across $\partial C_q$ varies continuously with $q$ and
fixes $\partial C_q$ pointwise. Hence $F_{C_{q_j}}\to F_{C_q}$
uniformly on $S^n$.
Suppose now that $q=0$. We may pass to a subsequence, still denoted
by $(p_j,q_j)$, on which either $q_j=0$ for every $j$, or $q_j\ne0$
for every $j$ and $q_j/|q_j|\to u$ for some $u\in S^n$. In the first case,
$F_{C_{q_j}}=F_{C_0}=\Id$ for every $j$. In the second case,
for each $x\ne u$,
\[
 \left\langle x,\frac{q_j}{|q_j|}\right\rangle
 \longrightarrow \langle x,u\rangle<1,
 \qquad
 1-|q_j|\longrightarrow1.
\]
Thus $x\in C_{q_j}$ for all sufficiently large $j$, and hence
$F_{C_{q_j}}(x)=x=F_{C_0}(x)$.

At each point $x$ where $F_{C_{q_j}}(x)\to F_{C_q}(x)$, we now
consider the convergence of $\gamma_{p_j}$ near $F_{C_q}(x)$.
For $|p|<1$, $\gamma_{p_j}\to\gamma_p$ uniformly on $S^n$, whereas
for $|p|=1$ the convergence is locally uniform on
$S^n\setminus\{-p\}$. In the latter case, we therefore exclude
the points $x$ for which $F_{C_q}(x)=-p$. There are at most two
such points. It follows that
\[
 \gamma_{p_j}\circ F_{C_{q_j}}\longrightarrow\gamma_p\circ F_{C_q}
\]
pointwise outside a finite subset of $S^n$. This finite set has measure zero with respect to
$(\alpha\circ Y)_*(\dd A_g)$. Hence $\Phi_{p_j,q_j}\to\Phi_{p,q}$
almost everywhere on $M$. The bound $|\Phi_{p_j,q_j}-\Phi_{p,q}|\le2$
then gives convergence in $L^1(M,\dd A_g)$ by dominated convergence.
Since every subsequence admits a subsequence with the same $L^1$
limit $\Phi_{p,q}$, the full sequence converges to $\Phi_{p,q}$ in
$L^1$. Thus $(p,q)\mapsto\Phi_{p,q}$ is continuous in $L^1(M,\dd A_g)$.

Therefore, by Lemma~\ref{lem:selection}, there exist
$p\in\B^{n+1}$ and $q\in\overline{\B}^{n+1}$ such that
\[
 \lambda_2(g)\Area(M,g)\le 2E_g(\Phi_{p,q}).
\]
Choose $\xi\in\B^{n+1}$ so that
$(\gamma_p\circ\alpha)^*g_{S^n}=W_\xi g_{S^n}$. If $q\ne0$, choose
$\zeta\in\B^{n+1}$ so that
\[
 (\gamma_p\circ\sigma_{C_q}\circ\alpha)^*g_{S^n}=W_\zeta g_{S^n}.
\]
If $q=0$, set $\zeta=\xi$. By conformal invariance of the Dirichlet
energy functional on surfaces, we may compute the energy with respect
to $g_0$. Integrating over the branches as in \eqref{eq:energy},
we obtain
\[
 E_g(\Phi_{p,q})
 =E_{g_0}(\Phi_{p,q})
 \le \frac12\int_M \max\{W_\xi\circ Y,W_\zeta\circ Y\}
              |dY|_{g_0}^2\,\dd A_{g_0}.
\]
Taking the supremum on the right over $\xi,\zeta\in\B^{n+1}$ gives
a bound independent of $g$. Taking the supremum over $g\in[g_0]$
proves the lemma.
\end{proof}

\subsection{Test maps on the torus}

We now apply Lemma~\ref{lem:folded-estimate} to the conformal
classes of flat tori.
Let $T_\tau=\C/(\Z+\tau\Z)$, where $\tau=a+ib$, and let
$g_\tau=g_{a,b}$ denote its Euclidean metric. The map
$(u,v)\mapsto u+\tau v$ induces a diffeomorphism
$\iota_{a,b}:T_{0,1}\to T_\tau$. In the standard coordinates
$(u,v)$ on $T_{0,1}$, write $\dd\mu=\dd u\,\dd v$. Then
\[
 \iota_{a,b}^*g_{a,b}=(\dd u+a\,\dd v)^2+b^2\,\dd v^2,
 \qquad
 \dd A_{\iota_{a,b}^*g_{a,b}}=b\,\dd\mu.
\]
Throughout this subsection we identify each $g\in[g_{a,b}]$ with
its pullback by $\iota_{a,b}$.

For $1/2\le r<1$, consider the embedding
\begin{equation}\label{eq:product}
 Y_r:T_{0,1}\to S^3\subset\C^2,\qquad
 Y_r(u,v)=\bigl(\sqrt r\,e^{2\pi i v},
                 \sqrt{1-r}\,e^{2\pi i u}\bigr).
\end{equation}
For $\xi=\rho\nu$ with $0\le\rho<1$ and $\nu\in S^3$, it follows
from \eqref{eq:weight} that
\begin{equation}\label{eq:factor}
 W_{\rho\nu}(y)=\frac{1-\rho^2}{(1+\rho\langle\nu,y\rangle)^2}.
\end{equation}

\begin{lemma}\label{lem:affine}
For every $(a,b)\in\mathcal M$ and $1/2\le r<1$,
\begin{equation}\label{eq:affine}
 \Lambda_2(a,b)\le
 \frac{4\pi^2}{b}\bigl[r+(1-r)(a^2+b^2)\bigr]
 \sup_{\xi,\zeta\in\B^4}
 \int_{T_{0,1}}\max\{W_\xi(Y_r),W_\zeta(Y_r)\}\,\dd\mu .
\end{equation}
\end{lemma}

\begin{proof}
Since $Y_r$ is an embedding, $(Y_r)_*(\dd A_{g_\tau})$
has no atoms. By \eqref{eq:product},
\[
 Y_r^*g_{S^3}=4\pi^2\bigl((1-r)\,\dd u^2+r\,\dd v^2\bigr).
\]
Taking the trace with respect to $g_\tau=|\dd u+\tau\,\dd v|^2$
and using $\dd A_{g_\tau}=b\,\dd\mu$, we obtain
\[
 |dY_r|_{g_\tau}^2\,\dd A_{g_\tau}
 =\frac{4\pi^2}{b}\bigl[r+(1-r)(a^2+b^2)\bigr]\,\dd\mu .
\]
Substitution in Lemma~\ref{lem:folded-estimate} gives
\eqref{eq:affine}.
\end{proof}

To apply Lemma~\ref{lem:folded-estimate}, we first establish the following estimate.

\begin{lemma}\label{lem:fixed-product}
For $r=2/3$ and every $\xi,\zeta\in\B^4$,
\[
 \int_{T_{0,1}}\max\{W_\xi(Y_r),W_\zeta(Y_r)\}\,\dd\mu
 \le 1+\sqrt{15/32}.
\]
\end{lemma}

\begin{proof}
Write $W_\xi$ for $W_\xi\circ Y_r$ and set
$I_\xi=\int_{T_{0,1}}W_\xi\,\dd\mu$. By symmetry, we may assume that
$|\xi|\ge|\zeta|$. Set $m=1-|\xi|^2$. Since
$\int\max\{W_\xi,W_\zeta\}\,\dd\mu
=I_\xi+I_\zeta-\int\min\{W_\xi,W_\zeta\}\,\dd\mu$,
it suffices to prove
\begin{equation}\label{eq:fixed-mean}
 I_\xi\le\sqrt{15/32}+\frac{m}{(1+\sqrt m/2)^2}
\end{equation}
and
\begin{equation}\label{eq:fixed-overlap}
 1-I_\zeta+\int\min\{W_\xi,W_\zeta\}\,\dd\mu
 \ge\frac{m}{(1+\sqrt m/2)^2}.
\end{equation}

To prove \eqref{eq:fixed-mean}, write $\xi=(\xi_1,\xi_2)\in\C^2$,
with $\xi_j=|\xi_j|e^{i\alpha_j}$. In the coordinates
$\varphi=2\pi u-\alpha_2$ and $\varphi+\delta=2\pi v-\alpha_1$,
we have $\dd\mu=(2\pi)^{-2}\,\dd\varphi\,\dd\delta$ and
$\langle\xi,Y_r\rangle=\operatorname{Re}\bigl(e^{i\varphi}z(\delta)\bigr)$,
where 
\[
z(\delta)=\sqrt r\,|\xi_1|e^{i\delta}+\sqrt{1-r}\,|\xi_2|.
\]
Since $|z(\delta)|\le|\xi|<1$, we may integrate first in $\varphi$
using the identity
\[
 \frac{1}{2\pi}\int_0^{2\pi}
 \frac{\dd\varphi}{(1+\operatorname{Re}(e^{i\varphi}z))^2}
 =(1-|z|^2)^{-3/2},\qquad |z|<1.
\]
It follows from \eqref{eq:weight} that
\[
 I_\xi=\frac{m}{2\pi}\int_0^{2\pi}
       \frac{\dd\delta}{(1-|z(\delta)|^2)^{3/2}}.
\]
Set $A_\pm=\sqrt{1-\bigl(\sqrt r\,|\xi_1|\pm\sqrt{1-r}\,|\xi_2|\bigr)^2}$.
Expanding $|z(\delta)|^2$ gives
$1-|z(\delta)|^2=A_+^2\cos^2(\delta/2)+A_-^2\sin^2(\delta/2)$.
We first set $\theta=\delta/2$ and use symmetry about $\theta=\pi/2$.
The substitution $\tan\theta=(A_+/A_-)\tan\varphi$ then gives
\[
 \begin{aligned}
 I_\xi
 &=\frac{2m}{\pi}\int_0^{\pi/2}
   \frac{\dd\theta}
        {(A_+^2\cos^2\theta+A_-^2\sin^2\theta)^{3/2}}\\
 &=\frac{2m}{\pi A_+^2A_-^2}\int_0^{\pi/2}
   \bigl(A_-^2\cos^2\varphi+A_+^2\sin^2\varphi\bigr)^{1/2}
   \,\dd\varphi\\
 &=P\!\left(\frac{m}{A_+^2A_-},\frac{m}{A_+A_-^2}\right),
 \end{aligned}
\]
where
\[
 P(x,y)=\frac{2}{\pi}\int_0^{\pi/2}
 \bigl(x^2\cos^2\theta+y^2\sin^2\theta\bigr)^{1/2}\,\dd\theta,
 \qquad x,y\ge0.
\]

Since $r=2/3$, we have
\[
 A_+^2A_-^2
 =\frac89\,m+\frac19\bigl(1-2|\xi_1|^2+|\xi_2|^2\bigr)^2
 \ge\frac89\,m.
\]
Together with $A_-\ge A_+\ge\sqrt m$, this yields
\[
 0<y\le x\le\frac{\sqrt m}{A_+}\le1,
 \qquad
 xy=\frac{8m^2}{9(A_+A_-)^3}
 \le\frac{3\sqrt m}{2\sqrt2}.
\]
To compare $P(x,y)$ with $P(1,xy)$, note that
$(1-x)(1-y)\ge0$ gives $y\le1+xy-x$. Moreover, since $xy\le x\le1$,
the point $(x,1+xy-x)$ lies on the segment joining $(1,xy)$ and
$(xy,1)$. Monotonicity in the second variable, followed by convexity
and symmetry of $P$, gives
\[
 P(x,y)\le P(x,1+xy-x)\le P(1,xy).
\]
Consequently,
\[
 \frac{2\sqrt2}{3}I_\xi
 \le P\!\left(1,\frac{3\sqrt m}{2\sqrt2}\right)
 =\frac{2}{\pi}\int_0^{\pi/2}
   \sqrt{\cos^2\theta+(9m/8)\sin^2\theta}\,\dd\theta.
\]
For any $\ell>0$, we apply Cauchy--Schwarz and then substitute
$t=\tan\theta$ to obtain
\begin{equation}\label{eq:fixed-weight}
 \begin{aligned}
 I_\xi^2
 &\le\frac{9(1+\ell^2)}{16}\,\frac{2}{\pi}
      \int_0^{\pi/2}
      \frac{\cos^2\theta+(9m/8)\sin^2\theta}
           {\cos^2\theta+\ell^2\sin^2\theta}\,\dd\theta\\
 &=\frac{9(1+\ell^2)}{16(1+\ell)}
   \left(1+\frac{9m}{8\ell}\right).
 \end{aligned}
\end{equation}
Taking $\ell=1/2$ and $\ell=3/4$ gives
\[
 I_\xi^2\le
 \min\left\{
   \frac{15}{32}\left(1+\frac{9m}{4}\right),
   \frac{225}{448}\left(1+\frac{3m}{2}\right)
 \right\},
 \qquad 0<m\le1.
\]

Define
\[
 G(m)=\left(\sqrt{15/32}+\frac{m}{(1+\sqrt m/2)^2}\right)^2,
 \qquad 0\le m\le1.
\]
Differentiation shows that $G$ is concave, and direct evaluation gives
\[
 G(0)=\frac{15}{32},\qquad
 G(1/9)\ge\frac{75}{128},\qquad
 G(1)\ge\frac{1125}{896}.
\]
By concavity, $G(m)\ge\frac{15}{32}(1+\frac{9m}{4})$ on $[0,1/9]$
and $G(m)\ge\frac{225}{448}(1+\frac{3m}{2})$ on $[1/9,1]$.
Thus $I_\xi^2\le G(m)$ for $0<m\le1$, which proves
\eqref{eq:fixed-mean}.

We now turn to \eqref{eq:fixed-overlap}. By \eqref{eq:weight} and $\int Y_r\,\dd\mu=0$, we have
$W_\xi^{-1/2}=\frac{1+\langle\xi,Y_r\rangle}{\sqrt m}$ and
$\int W_\xi^{-1/2}\,\dd\mu=\frac{1}{\sqrt m}$.
Since $|\xi|\ge|\zeta|$, it follows that
\[
 \max\{W_\xi^{-1/2},W_\zeta^{-1/2}\}
 \le W_\xi^{-1/2}
    +\frac{\bigl(\langle\zeta-\xi,Y_r\rangle\bigr)_+}
           {\sqrt{1-|\zeta|^2}}.
\]
To estimate the last term, let $w=(w_1,w_2)\in\C^2$. Then
\[
 \langle w,Y_r(u+t,v+t)\rangle
 =\operatorname{Re}\!\left[
   e^{2\pi it}\bigl(\sqrt r\,\overline{w_1}e^{2\pi iv}
   +\sqrt{1-r}\,\overline{w_2}e^{2\pi iu}\bigr)\right].
\]
For any $a=|a|e^{i\theta}\in\C$, integration over one period gives
\[
 \int_0^1\bigl(\operatorname{Re}(e^{2\pi it}a)\bigr)_+\,\dd t
 =|a|\int_0^1\bigl(\cos(2\pi t+\theta)\bigr)_+\,\dd t
 =\frac{|a|}{\pi}.
\]
Using this identity to integrate in $t$ and then applying
Cauchy--Schwarz on $T_{0,1}$, we obtain
\[
 \begin{aligned}
 \int_{T_{0,1}}\bigl(\langle w,Y_r\rangle\bigr)_+\,\dd\mu
 &=\int_{T_{0,1}}\int_0^1
   \bigl(\langle w,Y_r(u+t,v+t)\rangle\bigr)_+\,\dd t\,\dd\mu\\
 &=\frac1\pi\int_{T_{0,1}}
   \left|\sqrt r\,\overline{w_1}e^{2\pi iv}
         +\sqrt{1-r}\,\overline{w_2}e^{2\pi iu}\right|\,\dd\mu\\
 &\le\frac1\pi\sqrt{r|w_1|^2+(1-r)|w_2|^2}
 \le\frac{|w|}{\sqrt{14}},
 \end{aligned}
\]
where the last inequality uses $r=2/3$.

Applying this estimate with $w=\zeta-\xi$ and using
$|\zeta-\xi|\le1+|\zeta|$, we deduce from Jensen's inequality for
$t\mapsto t^{-2}$ that
\begin{equation}\label{eq:fixed-min}
 \int\min\{W_\xi,W_\zeta\}\,\dd\mu
 \ge\left(\int\max\{W_\xi^{-1/2},W_\zeta^{-1/2}\}\,\dd\mu\right)^{-2}
 \ge M_\xi(|\zeta|),
\end{equation}
where $M_\xi(v)=\bigl(m^{-1/2}+\sqrt{(1+v)/(14(1-v))}\bigr)^{-2}$
for $0\le v<1$.
For $0\le v\le|\xi|$, differentiating $M_\xi$ and using $1-v^2\ge m$
gives
\begin{equation}\label{eq:fixed-slope}
 \begin{aligned}
 -M_\xi'(v)
 &=\frac{2(1+v)}{\sqrt{14}}
   \left(\sqrt{\frac{1-v^2}{m}}+\frac{1+v}{\sqrt{14}}\right)^{-3}\\
 &\le\frac{2(1+v)/\sqrt{14}}{\bigl(1+(1+v)/\sqrt{14}\bigr)^3}
 \le\frac13,
 \end{aligned}
\end{equation}
where the last inequality follows from $2t/(1+t)^3\le1/3$ with
$t=(1+v)/\sqrt{14}$.

The formula for $-M_\xi'(v)$ in \eqref{eq:fixed-slope} is valid
and positive on $[0,1)$, so $M_\xi$ is strictly decreasing there.
Thus, if $|\zeta|\le5/9$, then
\[
 M_\xi(5/9)\le M_\xi(|\zeta|).
\]

If $5/9<|\zeta|\le|\xi|$, integrating \eqref{eq:fixed-slope} gives
\[
 M_\xi(5/9)-M_\xi(|\zeta|)
 =\int_{5/9}^{|\zeta|}\bigl(-M_\xi'(v)\bigr)\,\dd v
 \le\frac{|\zeta|-5/9}{3}.
\]
Combining the two cases, we obtain
\[
 M_\xi(5/9)-M_\xi(|\zeta|)
 \le\frac13\bigl(|\zeta|-5/9\bigr)_+.
\]
By Theorem~2.5 of Kang~\cite{Kang}, $I_\zeta\le1$. Applying
\eqref{eq:fixed-weight} to $\zeta$ with $\ell=1$, we obtain
\[
 1-I_\zeta
 \ge\frac{1-I_\zeta^2}{2}
 \ge\frac{(81|\zeta|^2-25)_+}{256}
 \ge\frac13\bigl(|\zeta|-5/9\bigr)_+.
\]
Combining the last two estimates with \eqref{eq:fixed-min}, we conclude
that
\[
 1-I_\zeta+\int\min\{W_\xi,W_\zeta\}\,\dd\mu
 \ge M_\xi(5/9)
 =\frac{m}{(1+\sqrt m/2)^2}.
\]
This proves \eqref{eq:fixed-overlap} and completes the proof.
\end{proof}

\begin{corollary}\label{cor:product-bound}
For every $(a,b)\in\mathcal M$,
\[
 \Lambda_2(a,b)
 \le \frac{(8+\sqrt{30})\pi^2(2+a^2+b^2)}{6b}.
\]
\end{corollary}

\begin{proof}
Take $r=2/3$ in Lemma~\ref{lem:affine} and apply
Lemma~\ref{lem:fixed-product}.
\end{proof}

\section{Conformal degeneration on the torus}
\label{sec:cylinder}

We prove the following upper bound for $\Lambda_k(a,b)$, which yields
the third bound in \eqref{eq:main-intro} when $k=2$. The strict lower
bound $\Lambda_k(a,b)>8\pi k$ follows from Karpukhin and
Medvedev~\cite{KM}. For the limit $\lim_{b\to\infty}\Lambda_1(a,b)=8\pi$, see
Nadirashvili~\cite{Nad} and
Girouard~\cite{Gir}.
\begin{theorem}\label{thm:cylinder}
For every $(a,b)\in\mathcal M$ and every integer $k\ge1$,
\[
 \Lambda_k(a,b)
 \le 8\pi k+\frac{2\pi^2}{b}\left\lceil\frac{k}{2}\right\rceil,
\]
where $\lceil k/2\rceil$ denotes the least integer greater than or
equal to $k/2$.
\end{theorem}

\begin{proof}
Fix a metric $g=\omega(x,y)|\dd z|^2$ in $[g_\tau]$, where
$z=x+iy$, and set $\lambda=\lambda_k(g)$. Since $\omega$ is
$1$-periodic in $x$ and $\omega(x,y+b)=\omega(x-a,y)$, the function
\[
 \bar\omega(y)=\int_0^1\omega(x,y)\,\dd x
\]
is positive and $b$-periodic. For a nonzero $b$-periodic function
$u=u(y)$ in $H^1$, the Rayleigh quotient on $(T_\tau,g)$ reduces to
\[
 \frac{\int_{T_\tau}|du|_g^2\,\dd A_g}
      {\int_{T_\tau}u^2\,\dd A_g}
 =
 \frac{\int_0^b|u'|^2\,\dd y}
      {\int_0^b u^2\bar\omega\,\dd y}.
\]
Let $0=\mu_0<\mu_1\le\mu_2\le\cdots$ be the eigenvalues, counted
with multiplicity, of $-u''=\mu\bar\omega u$ on $\R/b\Z$.
Restricting the test spaces in the min--max characterization of
$\lambda_k(g)$ to functions of $y$ gives $\lambda\le\mu_k$.

Since $k\ge1$, a real eigenfunction corresponding to $\mu_k$ has
zero $\bar\omega$-mean and changes sign. Its zeros are simple, so
it has an even number of nodal intervals on $\R/b\Z$. By Courant's
nodal domain theorem, this number is at most $k+1$, and hence at
most $2\lceil k/2\rceil$. A longest nodal interval $I$ therefore
satisfies
\[
 |I|\ge\frac{b}{2\lceil k/2\rceil}.
\]
The eigenfunction has constant sign on $I$ and vanishes at its
endpoints. Thus $\mu_k$ is the first Dirichlet eigenvalue on $I$
with weight $\bar\omega$. Since $\lambda\le\mu_k$, we obtain
\begin{equation}\label{eq:interval}
 \lambda\int_I h^2\bar\omega\,\dd y
 \le\int_I |h'|^2\,\dd y
 \qquad\text{for every }h\in H^1_0(I).
\end{equation}

Let $m$ be the midpoint of $I$. Define $\theta$ to be continuous
on $\R/b\Z$, zero outside $I$, and affine on each half of $I$,
with $\theta(m)=\pi/2$. Set $h=\sin\theta$ and $\eta=\cos\theta$.
Then $h^2+\eta^2=1$, the restriction of $h$ to $I$ belongs to
$H^1_0(I)$, and $\eta(m)=0$. Moreover,
\begin{equation}\label{eq:cutoff}
 \int_0^b\bigl(|h'|^2+|\eta'|^2\bigr)\,\dd y
 =\int_I|\theta'|^2\,\dd y
 =\frac{\pi^2}{|I|}.
\end{equation}

Inequality \eqref{eq:interval} controls
$\lambda\int_{T_\tau}h^2\,\dd A_g$. To estimate
$\lambda\int_{T_\tau}\eta^2\,\dd A_g$, cut $T_\tau$ along the
circle $y=m$. The resulting cylinder is
$C=(\R/\Z)\times(m,m+b)$. Let $\sigma$ be the round metric of area
one on $S^2$. The map $z\mapsto e^{2\pi i(z-im)}$, followed by
inverse stereographic projection, defines a conformal embedding
$X:C\to(S^2,\sigma)$.

For $\varphi\in C^\infty(S^2)$, set $v=\varphi\circ X$. Since
$\eta$ vanishes at both ends of $C$, the product $\eta v$ has zero
trace on both sides of the cut and defines an $H^1$ function on
$T_\tau$. Expanding the Dirichlet integral and integrating by parts
in $y$, we find
\[
 \begin{aligned}
 \int_{T_\tau}
   \bigl(|d(\eta v)|_g^2-\lambda(\eta v)^2\bigr)\,\dd A_g
 &=\int_C\eta^2|\nabla v|^2\,\dd x\,\dd y\\
 &\quad-\int_C
   \bigl(\lambda\omega\eta^2+\eta\eta''\bigr)v^2\,\dd x\,\dd y.
 \end{aligned}
\]
Here $\nabla$ is the Euclidean gradient. The integration by parts
has no boundary term because $\eta=0$ at both ends of $C$ and
$\eta$ is $C^1$ across the endpoints of $I$.

Define $V$ on $X(C)$ by
\[
 V\,\dd A_\sigma
 =X_*\bigl((\lambda\omega\eta^2+\eta\eta'')\,\dd x\,\dd y\bigr)
\]
and set $V=0$ on its complement. On $C$, the function $\eta$ is
piecewise $C^2$ with bounded second derivative. Since $X$ extends
conformally across both boundary circles, $V\in L^\infty(S^2)$.
Conformal invariance of the Dirichlet integral and the bound
$0\le\eta\le1$ now give
\[
 \int_{T_\tau}
   \bigl(|d(\eta v)|_g^2-\lambda(\eta v)^2\bigr)\,\dd A_g
 \le
 \int_{S^2}\bigl(|d\varphi|_\sigma^2-V\varphi^2\bigr)\,\dd A_\sigma .
\]
By density, this inequality holds for every $\varphi\in H^1(S^2)$.

On any subspace where the quadratic form of $\Delta_\sigma-V$ is
negative definite, the map $\varphi\mapsto\eta(\varphi\circ X)$ is
therefore injective, and the quadratic form of $\Delta_g-\lambda$
is negative definite on its image. Since $\lambda=\lambda_k(g)$,
at most $k$ eigenvalues of $\Delta_g$ lie strictly below $\lambda$,
counted with multiplicity. The min--max principle thus implies that
$\Delta_\sigma-V$ has at most $k$ negative eigenvalues.

It follows from \cite[Theorem~2.7]{KNPPmax} that
$\int_{S^2}V\,\dd A_\sigma\le\Lambda_k(S^2)$, and
\cite[Theorem~1.2]{KNPP} gives $\Lambda_k(S^2)=8\pi k$.
Integrating $\eta\eta''$ by parts in the definition of $V$, we obtain
\[
 \lambda\int_{T_\tau}\eta^2\,\dd A_g
 =\int_{S^2}V\,\dd A_\sigma+\int_0^b|\eta'|^2\,\dd y
 \le 8\pi k+\int_0^b|\eta'|^2\,\dd y.
\]
Adding \eqref{eq:interval} with $h=\sin\theta$ and using
$h^2+\eta^2=1$ together with \eqref{eq:cutoff}, we conclude that
\[
 \begin{aligned}
 \lambda_k(g)\Area(T_\tau,g)
 &\le 8\pi k+\int_0^b\bigl(|h'|^2+|\eta'|^2\bigr)\,\dd y\\
 &=8\pi k+\frac{\pi^2}{|I|}
 \le 8\pi k+\frac{2\pi^2}{b}\left\lceil\frac{k}{2}\right\rceil .
 \end{aligned}
\]
Taking the supremum over $g\in[g_\tau]$ proves the theorem.
\end{proof}

Taking $k=2$ in Theorem~\ref{thm:cylinder} gives the third upper bound
in \eqref{eq:main-intro}.
\begin{corollary}\label{cor:cylinder}
For every $(a,b)\in\mathcal M$,
\[
 \Lambda_2(a,b)\le 16\pi+\frac{2\pi^2}{b}.
\]
\end{corollary}

\section{Estimates for conformal factors on the Clifford torus}\label{sec:heights}

Let $T_{0,1}=\R^2/\Z^2$ be the square torus with coordinates $(u,v)$
and area measure $\dd\mu=\dd u\,\dd v$. The Clifford embedding
$Y=Y_{1/2}\colon T_{0,1}\to S^3\subset\C^2$ from \eqref{eq:product}
is given by
\[
 Y(u,v)=\frac{1}{\sqrt2}\bigl(e^{2\pi i v},e^{2\pi i u}\bigr).
\]
For $\nu\in S^3$, let $h=\langle\nu,Y\rangle_{\R^4}$ be the height
function in the direction $\nu$. For $0\le\rho<1$, write
\[
 W=W_\rho(h)=\frac{1-\rho^2}{(1+\rho h)^2}.
\]
We use the following bounds to estimate the energy of the folded maps
under reparametrizations with fixed periods. Here $s_+=\max\{s,0\}$.

\begin{proposition}\label{prop:heights}
The following estimates hold uniformly in $\nu$.
\begin{enumerate}
\item[(i)] The integral $\int_{T_{0,1}} W\,\dd\mu$ is at most $1$
for $0\le\rho<1$ and strictly less than $31/40$ for $9/10\le\rho<1$.

\item[(ii)] The integral of $(W-9/20)_+$ satisfies
\begin{align}
 \int_{T_{0,1}}\bigl(W-\tfrac{9}{20}\bigr)_+\,\dd\mu
 &\le \frac{11}{20}
 && (0\le\rho\le24/25), \label{eq:moderate}\\
 \int_{T_{0,1}}\bigl(W-\tfrac{9}{20}\bigr)_+\,\dd\mu
 &\le \frac{2}{\pi}-\frac{2}{7}\sqrt{1-\rho^2}
 && (24/25\le\rho<1). \label{eq:strong}
\end{align}

\item[(iii)] For $24/25\le\rho<1$, the superlevel sets satisfy
\begin{equation}\label{eq:levels}
 \mu\{W>1\}\le\frac{\sqrt{1-\rho^2}}{\pi},
 \qquad
 \mu\{W>9/20\}\le\sqrt{1-\rho^2}.
\end{equation}
\end{enumerate}
\end{proposition}

\subsection{An upper bound for the integral of the conformal factor $W$}

To prove Proposition~\ref{prop:heights}\,\textup{(i)}, we compare
the integral of $W_\rho(h)$ in an arbitrary height direction with
its value in the direction $(1,1)/\sqrt2$.

\begin{lemma}\label{lem:height-comparison}
Let $Y=Y_{1/2}\colon T_{0,1}\to S^3$ be the Clifford embedding
given by \eqref{eq:product}. For $\nu\in S^3$, set
\[
 h=\langle\nu,Y\rangle_{\R^4},
 \qquad
 h_*=\left\langle\frac{(1,1)}{\sqrt2},Y\right\rangle_{\R^4}.
\]
Then for every convex function $f\colon[0,1]\to\R$,
\[
 \int_{T_{0,1}} f(h^2)\,\dd\mu
 \le \int_{T_{0,1}} f(h_*^2)\,\dd\mu.
\]
Moreover, for $0<\alpha<\gamma\le1$,
\begin{equation}\label{eq:height-density}
 \pi\,\mu\{\alpha<h_*<\gamma\}
 \le \int_\alpha^\gamma \frac{\dd z}{\sqrt z}.
\end{equation}
\end{lemma}

\begin{proof}
Write $\nu=(\nu_1,\nu_2)$ and set $\theta=2\pi v$, $\phi=2\pi u$.
For every bounded Borel function $F\colon[-1,1]\to\R$, translating
the two angles and then replacing $\theta$ by $\theta+\phi$ gives
\begin{equation}\label{eq:mix}
 \begin{aligned}
 \int_{T_{0,1}} F(h)\,\dd\mu
 &=\int_{T_{0,1}}
   F\!\left(\frac{1}{\sqrt2}\operatorname{Re}\!\left[
     e^{i\phi}\bigl(|\nu_1|e^{i\theta}+|\nu_2|\bigr)
   \right]\right)\,\dd\mu\\
 &=\int_{T_{0,1}}
   F\!\left(\sqrt{\frac{1+2|\nu_1\nu_2|\cos\theta}{2}}\,
            \cos\phi\right)\,\dd\mu,
 \end{aligned}
\end{equation}
where the second equality follows by translating $\phi$ at fixed
$\theta$. In particular, the distribution of $h$ is symmetric
about zero and $\int_{T_{0,1}} h^2\,\dd\mu=1/4$.

For convex $f$, the function
\[
 s\longmapsto
 \int_{T_{0,1}} f\!\left(\frac{1+s\cos\theta}{2}\cos^2\phi\right)
 \,\dd\mu
\]
is convex on $[-1,1]$ and even by the translation
$\theta\mapsto\theta+\pi$. It therefore attains its maximum at
$s=1$. By \eqref{eq:mix}, its values at $s=2|\nu_1\nu_2|$ and
$s=1$ are the integrals of $f(h^2)$ and $f(h_*^2)$, respectively.
Since $2|\nu_1\nu_2|\le1$, this proves the first inequality.

To prove \eqref{eq:height-density}, set
$(x,y)=(\sin(\theta/2),\sin(\phi/2))$ on $(-\pi,\pi)^2$. Then
\[
 h_*=\frac{\cos\theta+\cos\phi}{2}=1-x^2-y^2,
 \qquad
 \dd\mu=\frac{\dd x\,\dd y}{\pi^2\sqrt{(1-x^2)(1-y^2)}}.
\]
On $\{h_*>0\}$, we have $(1-x^2)(1-y^2)=h_*+x^2y^2\ge h_*$.
Integration in polar coordinates therefore gives
\[
 \pi\,\mu\{\alpha<h_*<\gamma\}
 \le 2\int_{\sqrt{1-\gamma}}^{\sqrt{1-\alpha}}
          \frac{t\,\dd t}{\sqrt{1-t^2}}
 =\int_\alpha^\gamma\frac{\dd z}{\sqrt z}.
\]
\end{proof}

\begin{proof}[Proof of Proposition~\ref{prop:heights}\,\textup{(i)}]
For $0\le\rho<1$, the function
\[
 f(u)=\frac{W_\rho(\sqrt u)+W_\rho(-\sqrt u)}{2}
     =(1-\rho^2)\frac{1+\rho^2u}{(1-\rho^2u)^2}
\]
is convex on $[0,1]$. Since the distributions of $h$ and $h_*$
are symmetric about zero, Lemma~\ref{lem:height-comparison} gives
\[
 \int_{T_{0,1}} W\,\dd\mu
 \le \int_{T_{0,1}} W_\rho(h_*)\,\dd\mu.
\]
Apply \eqref{eq:mix} with $\nu=(1,1)/\sqrt2$ and $F=W_\rho$.
Integrating first in $\phi$, we obtain
\[
 \begin{aligned}
 \int_{T_{0,1}} W_\rho(h_*)\,\dd\mu
 &=\frac{2}{\pi}\int_0^{\pi/2}
   \frac{1-\rho^2}{(1-\rho^2\sin^2 t)^{3/2}}\,\dd t\\
 &=\frac{2}{\pi}\int_0^{\pi/2}
   \sqrt{1-\rho^2\sin^2 s}\,\dd s,
 \end{aligned}
\]
where the second equality follows from the substitution
$\cot s=\sqrt{1-\rho^2}\tan t$. Applying
$\sqrt{1-v}\le1-v/2-v^2/8$ in the last integral yields
\begin{equation}\label{eq:mean}
 \int_{T_{0,1}} W\,\dd\mu
 \le 1-\frac{\rho^2}{4}-\frac{3\rho^4}{64}.
\end{equation}
The right-hand side is at most $1$ and is strictly less than $31/40$
for $\rho\ge9/10$.
\end{proof}

\subsection{Bounds for the integral of $(W-9/20)_+$}

For $\sqrt3/2\le\rho<1$, the comparison with $h_*$ in
Lemma~\ref{lem:height-comparison} reduces the estimate for
$\int_{T_{0,1}}(W-9/20)_+\,\dd\mu$ to a one-dimensional integral.

\begin{lemma}\label{lem:F-bounds}
For $\sqrt3/2\le\rho<1$, define
\[
 F(\rho)=\int_{z_{9/20}(\rho)}^1
 \left(W_\rho(-z)-\frac9{20}\right)\frac{\dd z}{\sqrt z},
\]
where $z_t(\rho)=\rho^{-1}\bigl(1-t^{-1/2}\sqrt{1-\rho^2}\bigr)$
for $t>0$. Then
\[
 \begin{aligned}
 F(\rho)&\le \frac{11\pi}{20}
 &&(\sqrt3/2\le\rho\le24/25),\\
 F(\rho)&\le 2-\frac{2\pi}{7}\sqrt{1-\rho^2}
 &&(24/25\le\rho<1).
 \end{aligned}
\]
\end{lemma}

\begin{proof}
We first show that $F$ is increasing. At $z=z_{9/20}(\rho)$,
we have $W_\rho(-z)=9/20$, so the integrand vanishes.
A direct computation therefore gives
\[
 F'(\rho)=\int_{z_{9/20}(\rho)}^1
          \partial_\rho W_\rho(-z)\,\frac{\dd z}{\sqrt z}.
\]
Using the identity
\[
 (1-\rho^2)\,\partial_\rho W_\rho(-z)
 =-\partial_z\bigl((1-z^2)W_\rho(-z)\bigr)
\]
and integrating by parts, we obtain
\[
 2(1-\rho^2)F'(\rho)
 =\int_{z_{9/20}(\rho)}^1
   \frac{\tfrac9{20}(1+3z^2)-(1-z^2)W_\rho(-z)}
        {z^{3/2}}\,\dd z.
\]
The integrand is positive, since
\[
 \begin{aligned}
 (1-z^2)W_\rho(-z)
 &=z^2+\frac{1-\rho^2}{\rho^2}
   -\left(z-\frac{1-\rho^2}{\rho(1-\rho z)}\right)^2\\
 &\le z^2+\frac13<\frac9{20}(1+3z^2).
 \end{aligned}
\]
In particular, $F(\rho)\le F(24/25)$ for $\sqrt3/2\le\rho\le24/25$.

It remains to estimate $F$ on $[24/25,1)$. Set
\[
 I_j=\int_{z_{9/20}(\rho)}^1
      (1-z)^j\left(W_\rho(-z)-\frac9{20}\right)\,\dd z,
 \qquad j=0,1.
\]
Integrating $F(\rho)-I_0$ and $I_1$ by parts gives
\begin{equation}\label{eq:F-I}
 \begin{aligned}
 F(\rho)-I_0
 &=\int_{z_{9/20}(\rho)}^1
   \frac{(1-z)^2}{(1+\sqrt z)^2}
   \frac{\dd}{\dd z}W_\rho(-z)\,\dd z\\
 &\le \frac{2I_1}{(1+\sqrt{z_{9/20}(\rho)})^2}
 \le \frac{19}{30}I_1.
 \end{aligned}
\end{equation}
Here $\partial_z W_\rho(-z)>0$. Moreover,
\[
 z_{9/20}'(\rho)
 =\frac1{\rho^2}
  \left(\frac{2\sqrt5}{3\sqrt{1-\rho^2}}-1\right)>0.
\]
Thus the coefficient of $I_1$ is largest at $\rho=24/25$,
which gives the last inequality in \eqref{eq:F-I}.

Set $v=\sqrt{1-\rho^2}/(1+\rho)$, so that $0<v\le1/7$.
Substituting $y=1-\rho z$ in the integrals defining $I_0$ and $I_1$
gives
\begin{align}
 \frac{2-I_0}{\sqrt{1-\rho^2}}
 &=\frac1{\rho}\left(\frac3{\sqrt5}-\frac{29}{20}v\right),
 \label{eq:I0}\\
 \frac{I_1}{\sqrt{1-\rho^2}}
 &=\frac{2v(1+v^2)}{(1-v^2)^2}\,
   g\!\left(\frac{3v}{2\sqrt5}\right),
 \label{eq:I1}
\end{align}
where $g(x)=\log(1/x)-3/2+2x-x^2/2$. On
$0<x\le3/(14\sqrt5)$, the derivative
\[
 (xg(x))'=\log(1/x)-\frac52+4x-\frac32x^2
\]
is decreasing and positive at the right endpoint. Thus $xg(x)$
increases from zero on this interval. Since $(1+v^2)/(1-v^2)^2$
is also increasing, the right-hand side of \eqref{eq:I1} attains
its maximum at $v=1/7$. Evaluating there gives
\[
 I_1\le\frac8{25}\sqrt{1-\rho^2}.
\]

Combining this bound with \eqref{eq:F-I} and \eqref{eq:I0}, we obtain
\[
 \frac{2-F(\rho)}{\sqrt{1-\rho^2}}
 \ge \frac1{\rho}\left(\frac3{\sqrt5}-\frac{29}{140}\right)
      -\frac{76}{375},
 \qquad 24/25\le\rho<1.
\]
At $\rho=24/25$, this gives $F(24/25)<11\pi/20$. By monotonicity,
$F(\rho)\le11\pi/20$ throughout $[\sqrt3/2,24/25]$. For
$24/25\le\rho<1$, using $1/\rho\ge1$ in the same estimate gives
$F(\rho)\le 2-(2\pi/7)\sqrt{1-\rho^2}$.
\end{proof}

\begin{proof}[Proof of Proposition~\ref{prop:heights}\,\textup{(ii)}]
Suppose first that $0\le\rho\le\sqrt3/2$.
By \eqref{eq:mean} and the identity
$(W-9/20)_+=W-9/20+(9/20-W)_+$, it suffices to show that
\[
 \int_{T_{0,1}}(9/20-W)_+\,\dd\mu
 \le \frac{\rho^2}{4}+\frac{3\rho^4}{64}.
\]

For $0\le z\le1$, consider the contributions from the heights $z$ and
$-z$. Since $W_\rho(z)\le W_\rho(-z)$, both contributions vanish if
$W_\rho(z)\ge9/20$. If $W_\rho(-z)\le9/20$, convexity of $W_\rho$
bounds their average by
\[
 \frac9{20}-\frac{W_\rho(z)+W_\rho(-z)}2
 \le \frac9{20}-W_\rho(0)=\rho^2-\frac{11}{20}.
\]
In the remaining case, only $z$ contributes. Using
$(1+\rho z)^2(1-\rho^2z^2)\le2$, we obtain
\[
 \frac12\left(\frac9{20}-W_\rho(z)\right)
 \le \frac{\rho^2}{4}-\frac1{40}
     +\frac{\rho^2(1-\rho^2)}4z^2.
\]
The distribution of $h$ is symmetric and
$\int_{T_{0,1}}h^2\,\dd\mu=1/4$ by \eqref{eq:mix}. Hence
\[
 \begin{aligned}
 \int_{T_{0,1}}(9/20-W)_+\,\dd\mu
 &\le \max\left\{0,\ \rho^2-\frac{11}{20},\
                   \frac{\rho^2}{4}-\frac1{40}\right\}
       +\frac{\rho^2(1-\rho^2)}{16}\\
 &\le \frac{\rho^2}{4}+\frac{3\rho^4}{64}.
 \end{aligned}
\]
For the last inequality, use $\rho^2(1-\rho^2)\le1/4$ and observe
that $11/20-13\rho^2/16+7\rho^4/64$ is decreasing on $[0,\sqrt3/2]$
and positive at $\rho=\sqrt3/2$. This proves \eqref{eq:moderate}
for $0\le\rho\le\sqrt3/2$.

Now suppose that $\sqrt3/2\le\rho<1$. By the definition of
$z_{9/20}(\rho)$, we have $\{W>9/20\}=\{h<-z_{9/20}(\rho)\}$.
The function $u\mapsto(W_\rho(-\sqrt u)-9/20)_+$ vanishes on
$[0,z_{9/20}(\rho)^2]$. For $z_{9/20}(\rho)^2<u\le1$, it is
increasing and has second derivative
\[
 \frac{\dd^2}{\dd u^2}W_\rho(-\sqrt u)
 =\frac{\rho(1-\rho^2)(4\rho\sqrt u-1)}
        {2u^{3/2}(1-\rho\sqrt u)^4}>0,
\]
since $4\rho z_{9/20}(\rho)>1$. It is therefore convex on $[0,1]$.

Since $z_{9/20}(\rho)>0$, the integrand $(W-9/20)_+$ vanishes
whenever $h\ge0$. To compare its integral with $F(\rho)$ from
Lemma~\ref{lem:F-bounds}, we use the symmetry of $h$ and $h_*$,
apply Lemma~\ref{lem:height-comparison} to
$u\mapsto(W_\rho(-\sqrt u)-9/20)_+$, and then use
\eqref{eq:height-density}. This gives
\begin{equation}\label{eq:F}
 \begin{aligned}
 \pi\int_{T_{0,1}}(W-9/20)_+\,\dd\mu
 &=\frac{\pi}{2}\int_{T_{0,1}}
   \left(W_\rho(-|h|)-\frac9{20}\right)_+\,\dd\mu\\
 &\le \pi\int_{\{h_*>z_{9/20}(\rho)\}}
   \left(W_\rho(-h_*)-\frac9{20}\right)\,\dd\mu\\
 &\le \int_{z_{9/20}(\rho)}^1
   \left(W_\rho(-z)-\frac9{20}\right)\frac{\dd z}{\sqrt z}
 =F(\rho).
 \end{aligned}
\end{equation}
Lemma~\ref{lem:F-bounds} now gives \eqref{eq:moderate} for
$\sqrt3/2\le\rho\le24/25$ and the integral estimate in
\eqref{eq:strong} for $24/25\le\rho<1$.
\end{proof}

\subsection{Area bounds for the superlevel sets of $W$}

To prove Proposition~\ref{prop:heights}\,\textup{(iii)}, we estimate
$\mu\{h>z\}$ uniformly in the direction of the height function $h$.

\begin{lemma}\label{lem:superlevels}
Let $Y=Y_{1/2}$ be the Clifford embedding in \eqref{eq:product},
and let $h=\langle\nu,Y\rangle_{\R^4}$ for $\nu\in S^3$.
For the height $h_*$ in the direction $(1,1)/\sqrt2$, we have
\begin{equation}\label{eq:superlevel}
 \mu\{h>z\}\le\mu\{h_*>z\}
 \le\frac2\pi(1-\sqrt z),
 \qquad 1/\sqrt2\le z\le1.
\end{equation}
Moreover,
\begin{equation}\label{eq:height-tail}
 \mu\{h>z\}\le\frac2\pi(1-z),
 \qquad 0\le z\le1.
\end{equation}
\end{lemma}

\begin{proof}
For $0\le z\le1$, set
\[
 q_z(u)=
 \begin{cases}
  \pi^{-1}\arccos(z/\sqrt u), & z^2<u\le1,\\
  0, & 0\le u\le z^2.
 \end{cases}
\]
Writing $\nu=(\nu_1,\nu_2)$ and integrating first in $\phi$
in \eqref{eq:mix}, we obtain
\[
 \mu\{h>z\}
 =\frac1{2\pi}\int_0^{2\pi}
   q_z\!\left(\frac{1+2|\nu_1\nu_2|\cos\theta}{2}\right)\,\dd\theta.
\]
The arguments of $q_z$ at $\theta$ and $\theta+\pi$ sum to $1$.
If $z\ge1/\sqrt2$, the smaller argument is at most $z^2$, so its
contribution vanishes. The larger argument is
$(1+2|\nu_1\nu_2|\,|\cos\theta|)/2$. Since $q_z$ is nondecreasing
and $2|\nu_1\nu_2|\le1$, the sum of the two contributions is
maximal when $2|\nu_1\nu_2|=1$, as in the direction of $h_*$.
Thus $\mu\{h>z\}\le\mu\{h_*>z\}$. Since $\mu\{h_*=1\}=0$,
\eqref{eq:height-density} gives
\[
 \mu\{h_*>z\}\le\frac1\pi\int_z^1\frac{\dd t}{\sqrt t}
 =\frac2\pi(1-\sqrt z).
\]
This proves \eqref{eq:superlevel} and, since $\sqrt z\ge z$,
also \eqref{eq:height-tail} for $1/\sqrt2\le z\le1$.

Suppose now that $0\le z<1/\sqrt2$. On $(z^2,1]$, the derivative
$q_z'(u)=z/(2\pi u\sqrt{u-z^2})$ is nonincreasing, so $q_z$ is
concave there. If both $u$ and $1-u$ exceed $z^2$, concavity gives
\[
 \frac{q_z(u)+q_z(1-u)}2\le q_z(1/2).
\]
Otherwise, at most one term is nonzero, and the average is at most
$q_z(1)/2$. Pairing $\theta$ with $\theta+\pi$ as above, we conclude
that
\[
 \mu\{h>z\}\le\frac1\pi
 \max\left\{\arccos(\sqrt2\,z),\,\frac12\arccos z\right\}.
\]
By concavity of $\arccos$, its tangent line at $1/\sqrt2$ gives
$\arccos x\le1+\pi/4-\sqrt2\,x\le2-\sqrt2\,x$ for $0\le x\le1$.
In particular, $\arccos(\sqrt2\,z)\le2(1-z)$. On the same interval
$0\le z<1/\sqrt2$, we also have
\[
 \frac12\arccos z\le1-\frac{z}{\sqrt2}
 \le1-z^2\le2(1-z).
\]
This proves \eqref{eq:height-tail}.
\end{proof}

\begin{proof}[Proof of Proposition~\ref{prop:heights}\,\textup{(iii)}]
Let $24/25\le\rho<1$. By the definition of $z_t(\rho)$ in
Lemma~\ref{lem:F-bounds} and the symmetry of $h$, we have
\[
 \mu\{W>t\}
 =\mu\{h<-z_t(\rho)\}
 =\mu\{h>z_t(\rho)\},
 \qquad t>0.
\]

For $t=1$, we have
$z_1(\rho)=\rho/(1+\sqrt{1-\rho^2})\ge3/4$, so
\eqref{eq:superlevel} applies. Since
$\rho z_1(\rho)=1-\sqrt{1-\rho^2}$,
\[
 z_1(\rho)-\left(1-\frac12\sqrt{1-\rho^2}\right)^2
 =(1-\rho)\left(z_1(\rho)-\frac{1+\rho}{4}\right)\ge0.
\]
Consequently,
\[
 \mu\{W>1\}
 \le\frac2\pi\bigl(1-\sqrt{z_1(\rho)}\bigr)
 \le\frac{\sqrt{1-\rho^2}}{\pi}.
\]

For $t=9/20$, we have $0<z_{9/20}(\rho)<1$. Applying
\eqref{eq:height-tail} at this level gives
\[
 \begin{aligned}
 \mu\{W>9/20\}
 &\le\frac2\pi\bigl(1-z_{9/20}(\rho)\bigr)\\
 &\le\frac2\pi\bigl(1-\rho z_{9/20}(\rho)\bigr)
 =\frac{4\sqrt5}{3\pi}\sqrt{1-\rho^2}
 \le\sqrt{1-\rho^2}.
 \end{aligned}
\]
\end{proof}

\section{Quasiconformal parametrizations with fixed periods}
\label{sec:period}

Fix $\tau=a+ib$, with $b>0$, and let $L_\tau:T_{0,1}\to T_\tau$
be the affine parametrization induced by $w=u+iv\mapsto u+\tau v$.
Its Beltrami coefficient is $\beta=(i-\tau)/(i+\tau)$, and we write
$k=|\beta|$. A parametrization $\psi:T_{0,1}\to T_\tau$ is marked
if its lift satisfies
\[
 \widetilde\psi(w+1)-\widetilde\psi(w)=1,
 \qquad
 \widetilde\psi(w+i)-\widetilde\psi(w)=\tau.
\]

Let $U\subset T_{0,1}$ be measurable, set $d=\mu(U)$, and denote
its characteristic function by $\ind_U$. For $0\le s\le1$, we
choose $z\in\C$ so that $z(1-s\ind_U)$ is the Beltrami coefficient
of a parametrization with these periods. When $s=1$, the Beltrami
coefficient vanishes almost everywhere on $U$.

\begin{lemma}\label{lem:period}
Suppose that $d\le9/100$ and $k\le2-\sqrt3$. For $0\le\eta\le9/100$,
let $r_\eta$ be the unique solution in $[0,31/100)$ of
\begin{equation}\label{eq:r}
 r\left(1-\frac{\eta}{1-r}\right)=k.
\end{equation}
For every $s\in[0,1]$, there exist a marked quasiconformal
homeomorphism $\psi_s:T_{0,1}\to T_\tau$ fixing the origin and a
constant $z\in\C$ such that
\[
 \mu_{\psi_s}=z(1-s\ind_U),
 \qquad |z|\le r_{sd}.
\]
For fixed $\tau$, the maps can be chosen so that whenever
$s_j\ind_{U_j}\to s\ind_U$ in measure with $\mu(U_j)\le9/100$,
the corresponding maps and their inverses converge uniformly to
$\psi_s$ and $\psi_s^{-1}$, respectively. At $s=0$, we have
$\psi_0=L_\tau$.
\end{lemma}

\begin{proof}
Write $\av{v}=\int_{T_{0,1}}v\,\dd\mu$ and set $m=1-s\ind_U$.
Let $\beurl=\partial_w\partial_{\bar w}^{-1}$ be the periodic
Beurling transform on functions of integral zero, extended by zero
on constants. Its Fourier multiplier has modulus one at each nonzero
frequency. In particular, $\|\beurl\|_{L^2\to L^2}=1$ and
$\av{\beurl v}=0$.

For $|z|<1$, define $V\in L^2(T_{0,1})$ and $f_m(z)$ by
\begin{equation}\label{eq:resolvent}
 V=zm(1+\beurl V),
 \qquad
 f_m(z)=\av{V}.
\end{equation}
Since $\|m\|_\infty\le1$, the Neumann series gives a unique solution
$V$ depending holomorphically on $z$. Thus $f_m$ is holomorphic on
the unit disk.

We relate $f_m(z)$ to the periods of the normalized solution
$\widetilde\psi$ of the Beltrami equation
$\widetilde\psi_{\bar w}=zm\,\widetilde\psi_w$ on $\C$, fixing
$0,1,\infty$~\cite{AB}. By periodicity of $m$, translation by
either $1$ or $i$ preserves the Beltrami coefficient. Hence
$\widetilde\psi$ conjugates each of these translations to a conformal
automorphism of $\C$ with no fixed point in $\C$, which is itself a
translation. The first period is $1$ by normalization.

Set $A_1=\av{\widetilde\psi_w}$ and
$B_1=\av{\widetilde\psi_{\bar w}}$. Averaging the derivatives in
the $u$ and $v$ directions over the unit square gives the two periods
$A_1+B_1=1$ and $i(A_1-B_1)$. It follows that
$\widetilde\psi(w)-A_1w-B_1\bar w$ is periodic, so
\[
 \widetilde\psi_w=A_1+\beurl\widetilde\psi_{\bar w}.
\]
The Beltrami equation now gives
$\widetilde\psi_{\bar w}=zm(A_1+\beurl\widetilde\psi_{\bar w})$.
By uniqueness for this linear equation,
$\widetilde\psi_{\bar w}=A_1V$, and hence $B_1=A_1f_m(z)$.
Since $A_1+B_1=1$, the second period is
\[
 i(A_1-B_1)=i\,\frac{1-f_m(z)}{1+f_m(z)}.
\]
It equals $\tau$ precisely when $f_m(z)=\beta$.

To solve this equation, we estimate $f_m(z)-z$.
Applying $\beurl$ to \eqref{eq:resolvent} and using
$\beurl m=\beurl(m-\av{m})$, we obtain
\[
 \|\beurl V\|_2
 \le |z|\,\|m-\av{m}\|_2+|z|\,\|\beurl V\|_2.
\]
Since $\av{\beurl V}=0$, averaging \eqref{eq:resolvent} and applying
Cauchy--Schwarz gives
\[
 \bigl|f_m(z)-z\av{m}\bigr|
 =|z|\,\bigl|\av{(m-\av{m})\beurl V}\bigr|
 \le \frac{|z|^2}{1-|z|}\,\|m-\av{m}\|_2^2.
\]
Here $\av{m}=1-sd$ and $\|m-\av{m}\|_2^2=s^2d(1-d)$. Therefore
\begin{equation}\label{eq:f-close}
 |f_m(z)-z|
 \le sd|z|+\frac{s^2d(1-d)|z|^2}{1-|z|}
 \le \frac{sd|z|}{1-|z|}.
\end{equation}

For $0\le\eta\le9/100$, the left-hand side of \eqref{eq:r} has
derivative $1-\eta/(1-r)^2>0$ on $[0,31/100]$. Its value at $0$
is zero, and its value at $31/100$ is at least $31/115>2-\sqrt3$.
This proves the existence and uniqueness of $r_\eta$. If
$r_{sd}<R\le31/100$, then on $|z|=R$, \eqref{eq:f-close} gives
\[
 |f_m(z)-z|
 \le\frac{sdR}{1-R}<R-k\le|z-\beta|.
\]
By Rouch\'e's theorem, $f_m-\beta$ has exactly one zero, counted
with multiplicity, in $|z|<R$. Taking $R=31/100$ and then letting
$R\downarrow r_{sd}$ shows that this zero is simple and has modulus
at most $r_{sd}$. For this choice of $z$, the normalized solution
descends to the required map $\psi_s:T_{0,1}\to T_\tau$. If $s=0$,
then $m=1$ and \eqref{eq:resolvent} gives $V\equiv z$. Thus
$z=\beta$, and the normalized lift is
$(w+\beta\bar w)/(1+\beta)=L_\tau(w)$.

It remains to prove continuity. Let $m_j=1-s_j\ind_{U_j}$ converge
to $m$ in measure. Since $0\le m_j\le1$, multiplication by $m_j$
converges strongly on $L^2(T_{0,1})$ to multiplication by $m$.
The Neumann series in \eqref{eq:resolvent} then gives
$f_{m_j}\to f_m$ locally uniformly on the unit disk. Every limit
point of the corresponding roots $z_j$ is therefore a zero of
$f_m-\beta$ in $|z|\le31/100$. Uniqueness gives $z_j\to z$.
The same series, evaluated at $z_j$, gives $V_j\to V$ in $L^2$.

At each root, $A_1=1/(1+\beta)$, so the derivatives of the
normalized lifts are
\[
 \widetilde\psi_{\bar w}=\frac{V}{1+\beta},
 \qquad
 \widetilde\psi_w=\frac{1+\beurl V}{1+\beta}.
\]
Thus both derivatives converge in $L^2(T_{0,1})$. The lifts fix
$0,1,\infty$ and have uniformly bounded quasiconformal dilatation.
By compactness of normalized quasiconformal maps~\cite{AB}, every
subsequence admits a subsequence converging locally uniformly to a
homeomorphism, with locally uniform convergence of the inverses.
The convergence of the derivatives determines the limit up to a
translation, and the value at the origin determines that translation.
Hence the lifts and their inverses converge locally uniformly to
$\widetilde\psi$ and $\widetilde\psi^{-1}$. Passing to the quotients
gives uniform convergence on $T_{0,1}$ and $T_\tau$.
\end{proof}

The distortion factor in the Dirichlet energy is
$\distort(t)=(1+t^2)/(1-t^2)$, evaluated at $t=|\mu_{\psi_s}|$.
For the map in Lemma~\ref{lem:period}, this argument is $|z|$ on
$T_{0,1}\setminus U$ and $(1-s)|z|$ on $U$. For the affine map
$L_\tau$, the factor is constant and equals
$K_0=\distort(k)=(1+a^2+b^2)/(2b)$.

\begin{lemma}\label{lem:cost}
Let $0\le d\le9/100$ and $0\le k\le2-\sqrt3$, and let $r_\eta$
be defined by \eqref{eq:r}. Set $K'=\distort(r_d)$. Then
\begin{equation}\label{eq:cost}
 0\le K'-K_0\le9k^2d,
 \qquad
 2k^2\le K'-1<\frac{11}{50}.
\end{equation}
Moreover, for $0\le s\le1$,
\begin{align}
 \distort(r_{sd})
 &\le (1-s)K_0+sK',\label{eq:convex-out}\\
 \distort((1-s)r_{sd})
 &\le (1-s)K_0+s.\label{eq:convex-in}
\end{align}
\end{lemma}

\begin{proof}
If $k=0$, then $r_\eta=0$ for every $\eta$, and the estimates
follow from $\distort(0)=1$. Suppose that $k>0$, and write $r=r_d$.
By \eqref{eq:r}, $r<31/100$, and $d\le9/100$, we have
\[
 0\le r-k=\frac{kd}{1-r-d}\le\frac53kd,
 \qquad
 r\le\frac{23}{20}k.
\]
Since $1-k^2\ge1-r^2>9/10$, substitution in
\[
 K'-K_0=\frac{2(r-k)(r+k)}{(1-r^2)(1-k^2)}
\]
gives $0\le K'-K_0\le9k^2d$. The remaining bounds in \eqref{eq:cost}
follow from $K'-1=2r^2/(1-r^2)$ and $k\le r<31/100$.

To prove \eqref{eq:convex-out}, write \eqref{eq:r} as
$r_\eta^2-(1+k-\eta)r_\eta+k=0$. Differentiation gives
\[
 \frac{\dd r_\eta}{\dd\eta}
 =\frac{r_\eta}{1+k-\eta-2r_\eta}>0,
\]
where the denominator is positive because $\eta\le9/100$ and
$r_\eta<31/100$. As $\eta$ increases, the numerator increases and
the denominator decreases. Hence $r_\eta$ is convex in $\eta$.
Since $\distort$ is increasing and convex on $[0,1)$, the function
$\eta\mapsto\distort(r_\eta)$ is convex as well. Applying convexity
between $0$ and $d$, with $r_0=k$, gives \eqref{eq:convex-out}.

Finally, \eqref{eq:r} and $d/(1-r_{sd})\le1/2$ give
\[
 \frac{k}{r_{sd}}
 =1-\frac{sd}{1-r_{sd}}
 \ge1-\frac{s}{2}\ge\sqrt{1-s}.
\]
It follows that $(1-s)^2r_{sd}^2\le(1-s)k^2$. Therefore
\[
 \distort((1-s)r_{sd})-1
 \le\frac{2(1-s)k^2}{1-(1-s)k^2}
 \le(1-s)(K_0-1),
\]
which proves \eqref{eq:convex-in}.
\end{proof}

\section{The Clifford torus with prescribed periods}\label{sec:clifford}

To obtain the first upper bound in \eqref{eq:main-intro}, we vary the
parametrization of the folded Clifford torus while keeping its periods
equal to $1$ and $\tau$.

\begin{proposition}\label{prop:core}
If $K_0\le 2/\sqrt3$, then every smooth metric $g\in[g_\tau]$
satisfies
\[
 \lambda_2(g)\Area(T_\tau,g)<4\pi^2K_0+8\pi.
\]
\end{proposition}

\begin{proof}
Fix $g\in[g_\tau]$. Since $K_0=(1+k^2)/(1-k^2)$ and $0\le k<1$, the hypothesis
$K_0\le2/\sqrt3$ is equivalent to $k\le2-\sqrt3$.
Let $Y=Y_{1/2}$ be the Clifford embedding in \eqref{eq:product},
so that $Y^*g_{S^3}=A|\dd w|^2$ on $T_{0,1}$, with $A=2\pi^2$.
For $p\in\B^4$ and $0<|q|\le1$, consider the folded map
\[
 \Phi_{p,q}=\gamma_p\circ F_{C_q}\circ Y.
\]
Write the conformal factors of its two branches as
$B=W_\xi\circ Y$ and $S=W_\zeta\circ Y$, ordered so that
$|\xi|\le|\zeta|$, and set $M=\max\{B,S\}$. All integrals with
respect to $\dd\mu$ are over $T_{0,1}$ unless otherwise indicated.

For a marked quasiconformal homeomorphism $\psi:T_{0,1}\to T_\tau$,
a change of variables on the two branches gives
\[
 \frac{E_{g_\tau}(\Phi_{p,q}\circ\psi^{-1})}{A}
 \le \int \distort(|\mu_\psi|)\,M\,\dd\mu.
\]
Indeed, the pullback metrics on the two branches are
$AB|\dd w|^2$ and $AS|\dd w|^2$. If $\sigma_1,\sigma_2$ are the
singular values of $d\psi$, the factor multiplying each branch
in the energy integral is
$\tfrac12(\sigma_1/\sigma_2+\sigma_2/\sigma_1)
=\distort(|\mu_\psi|)$. The set $Y^{-1}(\partial C_q)$ has area
zero, since it is a level set of the nonconstant real analytic
function $\langle q,Y\rangle$.

We shall choose $\psi=\psi_{p,q}$ so that the reparametrized maps
form an $L^1$-continuous family and
\begin{equation}\label{eq:goal}
 \frac{E_{g_\tau}(\Phi_{p,q}\circ\psi_{p,q}^{-1})}{A}
 <K_0+\frac2\pi .
\end{equation}
For the affine parametrization $\iota_{a,b}$ induced by $L_\tau$,
it suffices to bound $K_0\int M\,\dd\mu$. If $|\zeta|\le24/25$,
then
\[
 M\le\frac9{20}+(B-9/20)_++(S-9/20)_+,
\]
so \eqref{eq:moderate} gives $\int M\,\dd\mu\le31/20$. Since
$31/20<1+\sqrt3/\pi$, continuity of the integral in $(\xi,\zeta)$
and compactness give some $0<\varepsilon<1-24/25$ such that
$\int M\,\dd\mu<1+\sqrt3/\pi$ whenever
$|\zeta|\le24/25+\varepsilon$. If $|\xi|\ge9/10$,
Proposition~\ref{prop:heights}\,\textup{(i)} gives
$\int M\,\dd\mu\le\int(B+S)\,\dd\mu<31/20$.
As $K_0\le2/\sqrt3$, the affine parametrization therefore
satisfies \eqref{eq:goal} whenever
\begin{equation}\label{eq:affine-set}
 |\zeta|\le24/25+\varepsilon
 \qquad\text{or}\qquad
 |\xi|\ge9/10.
\end{equation}

Suppose now that $|\zeta|\ge24/25$ and $|\xi|\le24/25$. Set
$U=\{S>1\}$ and $d=\mu(U)$. By
Proposition~\ref{prop:heights}\,\textup{(iii)},
$d\le\sqrt{1-|\zeta|^2}/\pi<9/100$. We may therefore apply
Lemma~\ref{lem:period} with $s=1$. For this parametrization,
$\distort(|\mu_{\psi_1}|)=1$ on $U$ and
$\distort(|\mu_{\psi_1}|)\le K'$ on $U^c$, where
$K'=\distort(r_d)$ as in Lemma~\ref{lem:cost}.

By \eqref{eq:moderate} applied to $B$,
$\int M\,\dd\mu\le1+\int(S-9/20)_+\,\dd\mu$. Moreover,
$\int_U M\,\dd\mu\ge d+\int(S-1)_+\,\dd\mu$. Since
\[
 (S-9/20)_+-(S-1)_+\le\frac{11}{20}\ind_{\{S>9/20\}},
\]
we obtain
\begin{equation}\label{eq:local-energy}
 \begin{aligned}
 \int_U M\,\dd\mu+K'\int_{U^c}M\,\dd\mu
 &=K'\int M\,\dd\mu-(K'-1)\int_U M\,\dd\mu\\
 &\le K'+\int(S-9/20)_+\,\dd\mu
    +(K'-1)\left(\frac{11}{20}\mu\{S>9/20\}-d\right).
 \end{aligned}
\end{equation}
By \eqref{eq:cost}, we have
$(K'-K_0)-(K'-1)d\le7k^2d$. Applying
Proposition~\ref{prop:heights}\,\textup{(ii), (iii)} to $S$ in
\eqref{eq:local-energy} now gives
\begin{equation}\label{eq:absorption}
 \begin{aligned}
 \int_U M\,\dd\mu+K'\int_{U^c}M\,\dd\mu
 &\le K_0+\frac2\pi+
 \left(\frac{7k^2}{\pi}+\frac{11}{20}(K'-1)-\frac27\right)
 \sqrt{1-|\zeta|^2}\\
 &<K_0+\frac2\pi .
 \end{aligned}
\end{equation}
The coefficient of $\sqrt{1-|\zeta|^2}$ is negative because
$k\le2-\sqrt3$ and $K'-1<11/50$.

To choose the parametrization continuously between these two cases,
set
\[
 s=
 \min\left\{1,\frac{(|\zeta|-24/25)_+}{\varepsilon}\right\}
 \min\left\{1,\frac{(24/25-|\xi|)_+}{24/25-9/10}\right\}.
\]
If $s=0$, take $\psi_{p,q}=\iota_{a,b}$. If $s>0$, then
$|\xi|<24/25<|\zeta|$, so $S$ is uniquely determined.
Take $\psi_{p,q}=\psi_s$ from Lemma~\ref{lem:period} with
$U=\{S>1\}$. For $s=0$, \eqref{eq:goal} follows from
\eqref{eq:affine-set}, and for $s=1$ it follows from
\eqref{eq:absorption}. If $0<s<1$, then either
$|\zeta|<24/25+\varepsilon$ or $|\xi|>9/10$, so both estimates
apply. By \eqref{eq:convex-out} and \eqref{eq:convex-in},
\[
 \frac{E_{g_\tau}(\Phi_{p,q}\circ\psi_{p,q}^{-1})}{A}
 \le (1-s)K_0\int M\,\dd\mu
   +s\left(\int_U M\,\dd\mu+K'\int_{U^c}M\,\dd\mu\right)
 <K_0+\frac2\pi .
\]
For $q=0$, take $\psi_{p,0}=\iota_{a,b}$. Since $F_{C_0}=\Id$,
\eqref{eq:mean} gives
\[
 \frac{E_{g_\tau}(\gamma_p\circ Y\circ\iota_{a,b}^{-1})}{A}
 =K_0\int (W_p\circ Y)\,\dd\mu\le K_0.
\]
This proves \eqref{eq:goal} for every $p\in\B^4$ and
$q\in\overline{\B}^4$.

We verify the hypotheses of Lemma~\ref{lem:selection} for the family
on $T_\tau$ given by
\[
 F_{p,q}=
 \begin{cases}
  \Phi_{p,q}\circ\psi_{p,q}^{-1}, & |p|<1,\\
  p,                               & |p|=1.
 \end{cases}
\]
Each $F_{p,q}$ belongs to $W^{1,2}(T_\tau,S^3)$, since
$\Phi_{p,q}$ is Lipschitz and $\psi_{p,q}^{-1}$ is quasiconformal.
When $|q|=1$, the cap reflection is $R_q$, and the parameters of
the two branches are $p$ and $R_qp$. Their norms agree, so $s=0$.
The identities $F_{C_{-q}}=R_q\circ F_{C_q}$ and
$\gamma_{R_qp}\circ R_q=R_q\circ\gamma_p$ therefore give
\[
 F_{R_qp,-q}=R_q\circ F_{p,q}.
\]

For $|p|<1$ and $q\ne0$, the two branch transformations depend
continuously on $(p,q)$. Where $s>0$, the factor $S$ has strictly
larger parameter norm and is nonconstant and real analytic on
$T_{0,1}$. Thus $\mu\{S=1\}=0$, and $\ind_{\{S>1\}}$ depends
continuously in measure on the parameters. At $s=0$, continuity
of $s\ind_{\{S>1\}}$ follows from $0\le s\ind_{\{S>1\}}\le s$.
Lemma~\ref{lem:period} gives uniform convergence of the
parametrizations and their inverses.

We next show that the parametrizations converge to $\iota_{a,b}$
when $|p|\to1$ or when $q\to0$ with $p$ tending to an interior
point of $\B^4$. It suffices to consider sequences for which $s>0$.
If $|p|\to1$, then $|\zeta|\to1$, since $\gamma_p$ is one of the
two branch transformations and $|\zeta|\ge|p|$. If $q\to0$ and
$p$ tends to an interior point, the diameter of $S^3\setminus C_q$
tends to zero, whereas $\sigma_{C_q}$ maps this set onto the
interior of $C_q$. The maps $\gamma_p$ are uniformly bi-Lipschitz
along the sequence, so the Lipschitz constants of
$\gamma_p\circ\sigma_{C_q}$ tend to infinity. By \eqref{eq:weight},
this again implies $|\zeta|\to1$. In either case,
\[
 \mu\{S>1\}\le\frac{\sqrt{1-|\zeta|^2}}{\pi}\longrightarrow0.
\]
Hence $s\ind_{\{S>1\}}\to0$ in measure. Lemma~\ref{lem:period}
gives uniform convergence to $\iota_{a,b}$ and uniform convergence
of the inverses to $\iota_{a,b}^{-1}$.

Finally, let $(p_j,q_j)\to(p,q)$. If $q\ne0$, the folds
$F_{C_{q_j}}$ converge uniformly to $F_{C_q}$. If $q=0$, every
subsequence admits a further subsequence on which either $q_j=0$
for all $j$, or $q_j\ne0$ and $q_j/|q_j|\to e\in S^3$. In the
latter case, $F_{C_{q_j}}$ agrees with $\Id$ on each compact subset
of $S^3\setminus\{e\}$ for all sufficiently large $j$.
For $|p|<1$, the maps $\gamma_{p_j}$ converge uniformly to
$\gamma_p$. For $|p|=1$, they converge locally uniformly to $p$
away from $-p$. Since $Y$ is an embedding and $F_{C_q}$ has at
most two preimages of any point, the folded maps on $T_{0,1}$
converge locally uniformly outside a finite set along these
subsequences. The uniform convergence of the inverse
parametrizations then gives $F_{p_j,q_j}\to F_{p,q}$ almost
everywhere on $T_\tau$ along the same subsequences. Dominated
convergence yields continuity of $(p,q)\mapsto F_{p,q}$ in
$L^1(T_\tau,\dd A_g)$.

Lemma~\ref{lem:selection} now gives $p\in\B^4$ and
$q\in\overline{\B}^4$ for which, by conformal invariance of the
Dirichlet energy and \eqref{eq:goal},
\[
 \lambda_2(g)\Area(T_\tau,g)
 \le 2E_g(F_{p,q})
 =2E_{g_\tau}(F_{p,q})
 <2A\left(K_0+\frac2\pi\right)
 =4\pi^2K_0+8\pi .
\]
\end{proof}

\begin{proof}[Proof of Theorem~\ref{thm:main-intro}]
The nonzero eigenvalues of the flat metric $g_\tau$ are
$4\pi^2|m\tau-n|^2/b^2$, with
$(m,n)\in\Z^2\setminus\{(0,0)\}$. Since $(a,b)\in\mathcal M$,
the minimum of $|m\tau-n|$ is $1$. Indeed, for $|m|=1$ the
minimum over $n$ is $|\tau|\ge1$, and for $|m|\ge2$ we have
$|m\tau-n|\ge2b>1$. As $\Area(T_\tau,g_\tau)=b$, Theorem~B of
Colbois and El Soufi~\cite{CES} gives
\begin{equation}\label{eq:lower}
 \Lambda_2(a,b)\ge\Lambda_1(a,b)+8\pi
 \ge\lambda_1(g_\tau)\Area(T_\tau,g_\tau)+8\pi
 =\frac{4\pi^2}{b}+8\pi .
\end{equation}
If $a^2+b^2>1$, then
$\Lambda_1(a,b)>\lambda_1(g_\tau)\Area(T_\tau,g_\tau)$ by
Karpukhin~\cite[Theorem~1.1]{Kar}. Thus
$\Lambda_2(a,b)>4\pi^2/b+8\pi$ in this case.

Taking $r=2/3$ in Lemma~\ref{lem:affine} and applying
Lemma~\ref{lem:fixed-product} gives the middle bound in
\eqref{eq:main-intro}. Corollary~\ref{cor:cylinder} gives the last
bound. For $K_0\le2/\sqrt3$, taking the supremum over $g\in[g_\tau]$
in Proposition~\ref{prop:core} gives the first bound.

It remains to verify the first bound when $K_0>2/\sqrt3$. At
$b=\sqrt{1-a^2}$ we have $K_0=1/b\le2/\sqrt3$. Hence, on
$\mathcal M$, solving $(1+a^2+b^2)/(2b)>2/\sqrt3$ gives
\[
 b>\frac2{\sqrt3}+\sqrt{\frac13-a^2}>\frac4\pi .
\]
In particular, $a^2+b^2>4b/\pi$, so
\[
 16\pi+\frac{2\pi^2}{b}
 <\frac{2\pi^2(1+a^2+b^2)}{b}+8\pi .
\]
The first bound therefore follows from Corollary~\ref{cor:cylinder}
in this range as well.

Suppose now that $a^2+b^2=1$. Then $K_0=1/b\le2/\sqrt3$, so the
upper bound from Proposition~\ref{prop:core} agrees with
\eqref{eq:lower}. Since $\Lambda_1(a,b)=4\pi^2/b$ on this arc
by El Soufi, Ilias, and Ros~\cite[Corollary~2.1]{ESIR}, we obtain
\[
 \Lambda_2(a,b)=\Lambda_1(a,b)+8\pi=\frac{4\pi^2}{b}+8\pi .
\]
Proposition~\ref{prop:core} gives strict inequality for every
smooth metric in the conformal class.

To construct a maximizing sequence, rescale $g_\tau$ to a flat
metric $g_T$ with $\lambda_1(g_T)=2$, the first positive
eigenvalue of the unit round sphere. Then
$\Area(T_\tau,g_T)=2\pi^2/b$. Choose a flat coordinate disk on
which $g_T=|\dd z|^2$, and set
\[
 g_\varepsilon=
 \max\left\{1,\frac{4\varepsilon^2}
                    {(\varepsilon^2+|z|^2)^2}\right\}g_T
\]
on the disk, extending by $g_T$ outside it. For small $\varepsilon$,
the two conformal factors agree at
$|z|=r_\varepsilon=\sqrt{2\varepsilon-\varepsilon^2}$.
In the coordinate $z/\varepsilon$, the inner disk is isometric
to the unit round sphere with a geodesic disk removed. The radius
of the omitted disk tends to zero because
$r_\varepsilon/\varepsilon\to\infty$. The outer component is the
flat torus with the disk of radius $r_\varepsilon$ removed.
Their common boundary has length $2\pi r_\varepsilon\to0$, so
the limiting surface is the flat torus with a round sphere
attached at one point.

Dirichlet--Neumann bracketing along $|z|=r_\varepsilon$ gives
convergence of the spectrum to that of the disjoint union of the
torus and the sphere. Indeed, on each component the Dirichlet and
Neumann eigenvalues converge to those of the closed surface as the
removed disk shrinks~\cite[proof of Lemma~2.1]{CES}. The limiting
spectrum begins with $0,0,2$, and the total area tends to
$2\pi^2/b+4\pi$.

Smoothing the conformal factor in
$r_\varepsilon/2<|z|<2r_\varepsilon$ with uniform relative error
tending to zero gives smooth metrics in $[g_\tau]$. By the
min--max principle, their second eigenvalues still converge to $2$.
Their normalized second eigenvalues therefore converge to
$4\pi^2/b+8\pi$, and the limiting areas of the torus and the
sphere are in the ratio $\pi:2b$.
\end{proof}

\end{document}